\documentclass[12pt]{article}
\usepackage[numbers]{natbib}
\usepackage{fullpage}
\usepackage{amsmath}
\usepackage{amssymb}
\usepackage{amsthm}
\usepackage{enumitem}
\usepackage{makecell}
\usepackage{subcaption}
\usepackage{appendix}

\usepackage{tikz}
\usetikzlibrary{calc, fit}
\tikzset{
    vtx/.style={circle, draw, fill=black, inner sep=1.5pt},
    open/.style={circle, draw, inner sep=1.5pt, fill=white},
    vlabel/.style={
        anchor=north west,
        inner sep=0pt,
        text height=1.5ex,
        text depth=.5ex,
        font=\small
    }
}

\usepackage{xcolor}
\usepackage{listings}
\newtheorem{thm}{Theorem}[section]
\newtheorem*{thm*}{Theorem}
\newtheorem{lem}[thm]{Lemma}
\newtheorem{prop}[thm]{Proposition}
\newtheorem{cor}[thm]{Corollary}
\newtheorem{conj}[thm]{Conjecture}
\theoremstyle{remark}
\newtheorem{rem}{Remark}

\newcommand{\N}{\mathbb{N}}
\newcommand{\sset}{\subseteq}
\newcommand{\floor}[1]{\left\lfloor #1\right\rfloor}
\def\s{\operatorname{\mathaccent"017{s}}}
\def\sg#1#2#3{{#1+1\choose 2}+{#2+1\choose 2}+{#3+1\choose2}}
\def\set#1{\left\{#1\right\}}
\def\cart{\>\hbox{${\vcenter{\vbox{
    \hrule height 0.4pt\hbox{\vrule width 0.4pt height 6pt
    \kern5pt\vrule width 0.4pt}\hrule height 0.4pt}}}$}\>}

\begin{document}

\title{Slow Coloring of Ferrers Rook Graphs}
\author{Thomas Mahoney, Joe Rose IV}
\date{\today}
\maketitle

\begin{abstract}
The \emph{slow-coloring game} is played by Lister and Painter on a simple graph $G$.
Each round, Lister marks a nonempty subset $M$ of vertices that are uncolored.
Lister earns one point for each marked vertex.
Painter colors a subset of $M$ that is an independent set in $G$.
The game ends when all vertices are colored.
Lister seeks to maximize the score, while Painter seeks to minimize the score.
The \emph{sum-color cost} of $G$, denoted $\s(G)$,
is the value of the game under optimal play by both Lister and Painter.

The \emph{chromatic sum} of a graph $G$, denoted $\Sigma(G)$,
is the minimum sum $\sum_{v\in V(G)} \phi(v)$ over all proper colorings $\phi:V(G)\to\mathbb{Z}^+$.
If Lister marks all uncolored vertices on every round,
the final score will be at least $\Sigma(G)$, so $\s(G)\ge \Sigma(G)$.

For nonnegative integers $r, s, t$ with $r \ge s\ge t$,
construct $G_{r,s,t}$ from the disjoint union of three cliques of sizes $r$, $s$, and $t$
with vertex sets $\set{x_1,\dots,x_r}$, $\set{y_1,\dots,y_s}$, and $\set{z_1,\dots,z_t}$
by adding edges joining any pair of vertices that have the same subscript.
We prove that $\s(G_{r,s,t})=\Sigma(G_{r,s,t})$ for all $r\ge s\ge t\ge 0$.
When $t\ge3$, the value is $\sg{r}{s}{t}$.
From this, we show that if $H$ is a graph with at most 3 vertices and $r\ge 3$,
then the chromatic sum and the sum-color cost of the Cartesian product $H\cart K_r$ is $n(H){r+1\choose 2}$.
\end{abstract}

%%% Naming conventions
% k is an arbitrary round
% \ell is a specific round (usually when delta>0)
% i is always for a row index
% j is a dummy variable for rounds (usually j < k)
% r,s,t are reserved for row lengths
% q is a dummy variable for G_{q,1,1} and G*_q
% S is the score

\section{Introduction}\label{sec:intro}

In the \emph{slow-coloring game} (introduced in~\citep{MPW}), the players \emph{Lister} and \emph{Painter} take turns making moves on a simple graph $G$.
Each round, \emph{Lister} marks a non-empty set of uncolored vertices in $G$, earning 1 point for each marked vertex.
\emph{Painter} responds by selecting an independent subset of the marked set that will all be colored with a new color.
The game ends when all vertices are colored.
Lister's goal is to maximize the score, while Painter wants to minimize the score.
The \emph{sum-color cost} of $G$, denoted $\s(G)$, is the best score that both players can guarantee.

Since in each round Painter assigns a single color to an independent set of vertices, this game produces a proper coloring of $G$.
Because Painter's best response to a marked set depends only on that marked set, and not on previous choices made in the game,
we can think of colored vertices as being ``removed'' from the game, and describe the sum-color cost in terms of the following recursive formula.

\begin{prop}[\citep{MPW}]\label{prop:recurrence}
$\displaystyle \s(G)=\max_{\emptyset\ne M\subseteq V(G)}\left(|M| + \min\,\s(G-I)\right).$
\end{prop}

In studying optimal strategies for Lister and Painter,
we can reduce the set of moves that need to be considered with some simple observations.

\begin{rem}[\citep{MPW}]\label{simple}
On any graph, there are optimal strategies for Lister and Painter such that
Lister always marks a set $M$ inducing a connected subgraph, and Painter
always colors a maximal independent subset of $M$.
\end{rem}

Several preliminary results from~\citep{MPW} about the sum-color cost are used throughout this paper.

\begin{prop}[\citep{MPW}]\label{prelims}
Let $G$ and $H$ be simple graphs, and let $n\in\N$.
\begin{enumerate}
\item If $G_1$ and $G_2$ are disjoint subgraphs of $G$, then $\s(G)\ge\s(G_1)+\s(G_2)$.
\item If $H$ is a subgraph of $G$, then $\s(H)\le \s(G)$.
\item $\s(P_n)=\floor{\frac{3n}2}$
\item $\s(K_n)=\binom{n+1}2$
\end{enumerate}
\end{prop}

Introduced by Kubicka~\citep{KubickaThesis}, the \emph{chromatic sum} of a graph $G$, denoted $\Sigma(G)$,
is the minimum sum $\sum_{v\in V(G)} \phi(v)$ over all proper colorings $\phi:V(G)\to\mathbb{Z}^+$.
In the slow-coloring game, Lister scores at least $\Sigma(G)$ points by marking every remaining vertex on every round, leading to the following bound.

\begin{prop}[\citep{MPW}]\label{prop:greedy}
For every graph $G$, $\s(G)\ge\Sigma(G)$.
\end{prop}

Note that the inequality in Proposition~\ref{prop:greedy} may be strict,
since for stars, we have $\Sigma(K_{1,r})=r+2$ but from~\citep{MPW} we have $\s(K_{1,r})=r+1+\floor{\frac{-1+\sqrt{8r+1}}2}$.

Kubicka~\citep{KubickaThesis} determined the chromatic sums of complete graphs and paths to be $\Sigma(K_n)=\binom{n+1}2$ and $\Sigma(P_n)=\floor{\frac{3n}2}$.
Using~\citep{MPW}, we then have $\s(K_n)=\Sigma(K_n)$ and $\s(P_n)=\Sigma(P_n)$.

We now define the main family of graphs that we will study in this paper.
For nonnegative integers $r, s, t$ with $r \ge s\ge t$, construct $G_{r,s,t}$ from the disjoint union of three cliques of sizes $r$, $s$, and $t$
with vertex sets $\set{x_1,\dots,x_r}$, $\set{y_1,\dots,y_s}$, and $\set{z_1,\dots,z_t}$
by adding edges joining any pair of vertices that have the same subscript.
We view the three primary cliques of $G_{r,s,t}$ as \emph{rows} with the longest row first and the smallest row last.
Edges connecting vertices in the same row are \emph{horizontal} edges.
The added edges based on matching subscripts are then \emph{vertical} edges and are viewed as forming \emph{columns}.

The main result of this paper is the following identity.

\begin{thm}\label{thm:main}
Given $r\ge s\ge t\ge 0$, $\s(G_{r,s,t})=\Sigma(G_{r,s,t})$.
\end{thm}

We prove Theorem~\ref{thm:main} by showing that $\s(G_{r,s,t})=\sg{r}{s}{t}$, except in a small number of cases.
Using that $K_r + K_s + K_t$ is a subgraph of $G_{r,s,t}$, we obtain this as a lower bound on $\Sigma(G_{r,s,t})$.

\begin{prop}\label{prop:lowersum}
Given $r\ge s\ge t\ge 0$, $\Sigma(G_{r,s,t})\ge\sg{r}{s}{t}$
\end{prop}

Using $G\cart H$ to denote the \emph{cartesian product} of $G$ and $H$, note that $G_{r,r,0}=K_2\cart K_r$ and $G_{r,r,r} = K_3\cart K_r$.
Graphs of the form $K_n\cart K_r$ are called \emph{rook graphs} and the family of graphs $G_{r,s,t}$ are \emph{Ferrers rook graphs}
because they represent the adjacencies of a rook's moves on a Ferrers diagram~\citep{JMSWY}.
For $r\ge 3$, our proof of Theorem~\ref{thm:main} will show $\s(K_2\cart K_r)=2\binom{r+1}2$ and $\s(K_3\cart K_r)=3\binom{r+1}{2}$.
Using the monotonicity of both the chromatic sum and the sum-color cost, we obtain the following corollary.

\begin{cor}\label{cor:rook}
Let $r\ge3$ and let $H$ be a graph with $n(H)\le 3$.
Then $\s(H\cart K_r)=\Sigma(H\cart K_r)=n(H)\binom{r+1}2$.
\end{cor}
\begin{proof}
Let $n=n(H)$ and note that $n K_r\subseteq H\cart K_r \subseteq K_n \cart K_r$,
so both $\s(n K_r) \le \s(H\cart K_r) \le \s(K_n \cart K_r)$ and
$\Sigma(n K_r) \le \Sigma(H\cart K_r) \le \Sigma(K_n \cart K_r)$.
Since both $\s(n K_r)=\Sigma(n K_r)=n\binom{r+1}2$ and $\s(K_n\cart K_r)=\Sigma(K_n\cart K_r)=n\binom{r+1}2$, the result follows.
\end{proof}

When $0 \le t \le s \le r\le 3$, transposing the roles of rows and columns leads to two ways to represent the same graph. 
For example $G_{2,2,2} \cong G_{3,3,0}$.
Applying Proposition~\ref{prop:lowersum} to these representations gives lower bounds of 9 and 12.
In these cases, we want the larger lower bound provided by Proposition~\ref{prop:lowersum}.
Aside from these cases where $r\le 3$, the only exception to $\s(G_{r,s,t})=\sg{r}{s}{t}$ is $G_{r,1,1}$, which we address now.

For $r\ge s$, let $K_r$ have vertices $x_1,\dots, x_r$, and let $K_s$ have vertices $y_1,\dots,y_s$.
Define $\Gamma_{r,s}$ to be the graph with $r+s-1$ vertices obtained by merging $y_1$ into $x_1$.
Note that $\Gamma_{r,3}=G_{r,1,1}$, and Proposition~\ref{prop:gamma} then shows $\s(G_{r,1,1})=\binom{r+1}2+3$.
The letter ``$\Gamma$'' is used since the graph $G_{r,1,1}$ visually resembles $\Gamma$, which has a long first row and a single full column on the left.

\begin{prop}\label{prop:gamma}
For all $r\ge s$, $\s(\Gamma_{r,s})=\Sigma(\Gamma_{r,s})={r+1\choose2}+{s\choose2}$.
\end{prop}
\begin{proof}
First observe that $K_{r}+K_{s-1}$ is a subgraph of $\Gamma_{r,s}$, so by additivity $\Sigma(\Gamma_{r,s})\ge\Sigma(K_r+K_{s-1})=\binom{r+1}2+\binom{s}2$.

To prove the upper bound, let $X=\set{x_2,\dots,y_r}$ and $Y=\set{y_2,\dots,y_s}$ and use induction on the number of vertices $r+s-1$.
When $r+s-1=1$, we have $\Gamma_{1,1}$, which is equivalent to $K_1$ and so $\s(\Gamma_{1,1})=1={1+1\choose2}+{1\choose2}$.
Now suppose $r+s-1>1$ and let $M$ be the marked set on round 1.

Case 1: $x_1\in M$ and either $M\cap X=\emptyset$ or $M\cap Y=\emptyset$.
Then Painter removes $x_1$, and Lister scores at most $|M|+\s(K_{r-1}+K_{s-1})\le r+\binom{r}2+\binom{s}2=\binom{r+1}2+\binom{s}2$.

Case 2: $x_1\in M$, $M\cap X\ne\emptyset$, and $M\cap Y\ne\emptyset$.
Let $x' \in M\cap X$ and $y'\in M\cap Y$.
Then Painter removes $\set{x',y'}$.
Lister scores at most $|M|+\s(\Gamma_{r-1,s-1})\le r+s-1+\binom{r}2+\binom{s-1}2=\binom{r+1}2+\binom{s}2$.

Case 3: $M\sset X$.
Painter removes some $x' \in M$.
When $r>s$, the resulting graph is $\Gamma_{r-1,s}$, but when $r=s$, the resulting graph is $\Gamma_{s,r-1}$ since the larger index is always listed first.
For $r>s$, Lister's score is at most $|M|+\s(\Gamma_{r-1,s})\le r-1+\binom{r}2+\binom{s}2=\binom{r+1}2+\binom{s}2-1$.
For $r=s$, Lister's score is at most $|M|+\s(\Gamma_{s,r-1})\le r-1+\binom{s+1}2+\binom{r-1}2=r-1+\binom{r+1}2+\binom{r-1}2=\binom{r+1}2+\binom{r}2=\s(\Gamma_{r,r})$.

Case 4: $M\sset Y$.
Painter removes some $y' \in M$, and Lister scores at most $|M|+\s(\Gamma_{r,s-1})\le s-1 + \binom{r+1}2+\binom{s-1}2=\binom{r+1}2+\binom{s}2$.

In each case, the final score that Lister can achieve is at most $\binom{r+1}2+\binom{s}2$, as desired.
\end{proof}

\section{Setup for Proof of Theorem~\ref{thm:main}}\label{sec:setup}

For most values of $r$, $s$, and $t$, we will show $\s(G_{r,s,t})=\Sigma(G_{r,s,t})=\sg{r}{s}{t}$.
For some positions, however, the sum-color cost and chromatic sum are both greater by a small constant.
When transposing the roles of rows and columns of $G_{r,s,t}$ produces another representation of the same graph,
but where Proposition~\ref{prop:lowersum} provides a larger lower bound,
such as with $G_{2,2,2}$ and $G_{3,3,0}$,
we find that $\Sigma(G_{r,s,t}) > \sg{r}{s}{t}$.
This inequality occurs only in the cases in Figure~\ref{fig:transpose}.

The first six cases occur through transposing the position, and the seventh where we have $\Sigma(G_{r,1,1}) = \sg{r}11+1$ by Proposition~\ref{prop:gamma}.
In Figure~\ref{fig:transpose} the second column is both the lower bound provided by Proposition~\ref{prop:lowersum} for the transposed position.
The exact value of the chromatic sum, which is the same for the original and the transposed positions since they are the same graph, is given in the third column.
In the last column, we define $\sigma(G_{r,s,t})$ to be the difference $\Sigma(G_{r,s,t})-\left(\sg{r}{s}{t}\right)$.
We will prove $\s(G_{r,s,t})=\sg{r}st$ in all cases except for these seven,
which also proves $\sigma(G_{r,s,t})=0$ for the values given in the last column.

\begin{figure}
\centering
\begin{tabular}{l|l|c|c}
Lower bound for $G_{r,s,t}$ & \makecell{Lower bound for\\transposed $G_{r,s,t}$} & $\Sigma(G_{r,s,t})$ & $\sigma(G_{r,s,t})$\\
\hline
$\Sigma(G_{1,1,0})\ge2$  & $\Sigma(G_{2,0,0})\ge3$  & 3  & 1 \\
$\Sigma(G_{1,1,1})\ge3$  & $\Sigma(G_{3,0,0})\ge6$  & 6  & 3 \\
$\Sigma(G_{2,1,1})\ge5$  & $\Sigma(G_{3,1,0})\ge7$  & 7  & 2 \\
$\Sigma(G_{2,2,1})\ge7$  & $\Sigma(G_{3,2,0})\ge9$  & 9  & 2 \\
$\Sigma(G_{2,2,2})\ge9$  & $\Sigma(G_{3,3,0})\ge12$ & 12 & 3 \\
$\Sigma(G_{3,2,2})\ge12$ & $\Sigma(G_{3,3,1})\ge13$ & 13 & 1 \\
$\Sigma(G_{r,1,1})\ge\binom{r+1}{2}+2$ & N/A & $\binom{r+1}2+3$ & 1\\
\end{tabular}
\caption{Cases where $\Sigma(G_{r,s,t})\ne\sg{r}{s}{t}$}
\label{fig:transpose}
\end{figure}

We now state the more precise version of Theorem~\ref{thm:main}.

\begin{thm*}[Theorem~\ref{thm:main}, restated]\label{thm:main2}
Given $r\ge s\ge t\ge 0$, $\s(G_{r,s,t})=\Sigma(G_{r,s,t})=\sg{r}{s}{t}+\sigma(G_{r,s,t})$.
\end{thm*}

For the proof of Theorem~\ref{thm:main}, we provide an explicit strategy for Painter.

\begin{rem}\label{rem:painter}
Let $G$ denote the position at the start of a round and suppose Lister marks a set $M$.
Painter will choose an independent subset $D$ of $M$ according to the following rules:
\begin{enumerate}[label=Rule \arabic*:, leftmargin=2cm]
\item $D$ is a maximum independent subset in $G[M]$.
\item Among sets $D$ that satisfy Rule 1, choose $D$ to maximize $\sum_{v\in D} d(v)$.
\item Among sets $D$ that satisfy Rules 1 and 2, choose $D$ to avoid creating $P_2$ or $P_4$ as a component in $G-D$.
\end{enumerate}
\end{rem}

The strategy in Remark~\ref{rem:painter} is not optimal for all graphs;
however, for the positions encountered during the game played on $G_{r,s,t}$,
this strategy for Painter is sufficient to prevent Lister from scoring more than $\Sigma(G_{r,s,t})$ points.
When $r\le5$, the optimality of Remark~\ref{rem:painter}
is verified by the code in Appendix~\ref{sec:code}.
We then prove that this strategy is optimal when $r>5$.

Suppose Lister and Painter play the game on $G_{r,s,t}$ and that Painter follows the strategy listed in Remark~\ref{rem:painter}.
Let $S$ denote Lister's score at the end of the game.
To prove that $S\le \Sigma(G_{r,s,t})$, we count the points that Lister scores throughout the game,
noting that each point of Lister's score comes from marking a vertex.
We partition these points based on the row and round in which Lister earned them.
Let $M_k$ denote the set that Lister marked on round $k$,
and let $D_k$ denote the vertices Painter removed on round $k$.
Thus $S = \sum_{k\ge1}|M_k|$, and $\sum_{k\ge1}|D_k|=r+s+t$.

Partition $M_k$ into sets $M_{k,1}, M_{k,2}$, and $M_{k,3}$, which denote the marked vertices in rows 1, 2, and 3, respectively.
Thus we have $S = \sum_{k\ge1}|M_k| = \sum|M_{k,1}|+\sum|M_{k,2}|+\sum|M_{k,3}|$.

Next define two classes of sets to count the vertices in $M_{k,i}$ based on whether Painter removed a vertex from row $i$ on round $k$.
If Painter removed a vertex from row $i$ on round $k$, then we define $b_i(k)=n_i(k)-|M_{k,i}|$,
where $n_i(k)$ denotes the number of vertices remaining in row $i$ at the start of round $k$.
These are ``bad'' points for Lister because a vertex was removed from row $i$,
which means that Lister possibly could have marked more vertices from that row earning more points without additional vertices being removed.
If Painter did not remove a vertex from row $i$ on round $k$, then we define $e_i(k)=|M_{k,i}|$.
These are ``extra'' points that Lister scored without a vertex in that row being removed.
Thus $|M_{k,i}|=n_i(k)-b_i(k)$ on any round when Painter removes a vertex from row $i$,
and $|M_{k,i}|=e_i(k)$ on any round when Painter does not remove a vertex from row $i$.

Now fix some row $i$ and suppose that it contains $q$ vertices.
Consider the sum $\sum_{k\ge1}|M_{k,i}|$.
There are exactly $q$ rounds in which Painter removes a vertex from row $i$;
let $R_i$ be the indices corresponding to these rounds.
Each round in which a vertex from row $i$ is removed, $n_i$ decreases by 1,
so $\sum_{k\in R_i}n_i(k)=q + (q-1) + \cdots + 2 + 1 = {q+1\choose 2}$.
Thus we have $\sum_{k\ge1}|M_{k,i}| = \sum_{k\in R_i}(n_i(k)-b_i(k)) + \sum_{k\notin R_i}e_i(k)$.
Adopting the convention that $b_i(k)=0$ for $k\notin R_i$ and $e_i(k)=0$ for $k\in R_i$,
we combine the sums to get $\sum_{k\ge1}|M_{k,i}| = {q+1\choose 2} + \sum_{k\ge1}(e_i(k)-b_i(k))$.

Therefore $S = \sum_{i=1}^3\sum|M_{k,i}| = \sg{r}st + \sum_{i=1}^3\sum_{k\ge1}(e_i(k)-b_i(k))$.
Letting $e(k)=e_1(k)+e_2(k)+e_3(k)$ and $b(k)=b_1(k)+b_2(k)+b_3(k)$,
our goal is to show that $\sum_{k\ge1}(e(k)-b(k))$ is nonpositive.

\begin{figure}
\centering
\begin{subfigure}[b]{0.4\textwidth}
\centering
\begin{tikzpicture}
  \foreach \x/\y in {0/0, 0/1, 1/0, 1/2, 2/2}
    \node[vtx] (v\x\y) at (\x,\y) {};
  \foreach \x/\y in {0/2, 1/1}
    \node[open] (v\x\y) at (\x,\y) {};
  \draw (v00)--(v01)--(v02)--(v12)--(v22) (v00)--(v10)--(v11)--(v12) (v01)--(v11);
  \draw[bend left] (v00) to (v02) (v10) to (v12) (v02) to (v22);
  \node[draw=blue, thick, rounded corners=14pt, inner sep=10pt, fit=(v00) (v12)] {};
\end{tikzpicture}
\caption{$\delta(k)=1$}
\label{fig:posdelta}
\end{subfigure}
\hfill
\begin{subfigure}[b]{0.4\textwidth}
\centering
\begin{tikzpicture}
  \foreach \x/\y in {0/0, 0/1, 1/1, 1/2, 4/0, 2/2, 3/1, 3/2}
    \node[vtx] (v\x\y) at (\x,\y) {};
  \foreach \x/\y in {0/2, 2/1}
    \node[open] (v\x\y) at (\x,\y) {};
  \draw (v00)--(v02) (v21)--(v22) (v31)--(v32) (v11)--(v12);
  \draw (v00)--(v40) (v01)--(v21)--(v31) (v02)--(v32);
  \draw[bend left] 
    (v00) to (v02) (v01) to (v21) (v02) to (v22)
    (v11) to (v31) (v12) to (v32) (v01) to (v31) (v02) to (v32);
  \node[draw=blue, thick, rounded corners=14pt, inner sep=10pt, fit=(v01) (v22)] {};
\end{tikzpicture}
\caption{$\delta(k)=-2$}
\label{fig:negdelta}
\end{subfigure}
\caption{Examples of $\delta(k)$ given Lister's marked set}
\label{fig:delta}
\end{figure}
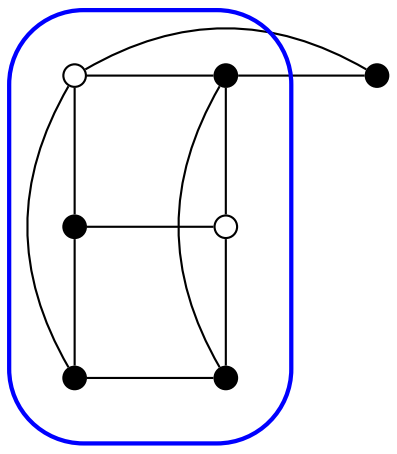
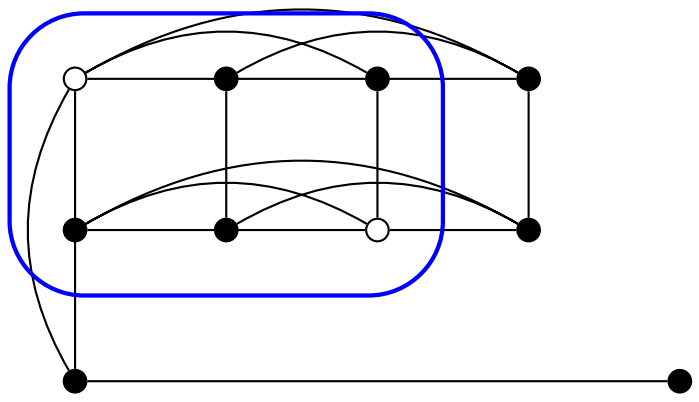

For each round $k$, define $\delta(k)=e(k)-b(k)$ and $\Delta(k) = \sum_{j=1}^k\delta(j)$.
For Lister, $\delta(k)$ represents ``surplus'' points when it is positive and ``deficit'' points when it is negative for a given round $k$.
See Figure~\ref{fig:delta} for two examples of computing $\delta(k)$ for some round $k$,
where Lister's marked set $M_k$ is enclosed in blue, and Painter removes $D_k$, which are the vertices marked with open circles.
In Figure~\ref{fig:posdelta}, we have $e(k)=e_3(k)=2$, and since $n_1(k)=3$ and $|M_{k,1}|=2$, we have $b(k)=b_1(k)=1$, resulting in $\delta(k)=1$.
In Figure~\ref{fig:negdelta}, $e(k)=0$, $b(k)=2$ with $b_1(k)=b_2(k)=1$, resulting in $\delta(k)=-2$.

Our goal is to show that $\sum_{k\ge1}\delta(k)\le 0$.
We prove the stronger statement that $\sum_{j=1}^k\delta(j)=\Delta(k) \le 0$ for each round $k$.
Until a round $\ell$ in which $\delta(\ell)>0$, there is nothing to show,
so we consider the earliest such round.
Suppose $G$ is such a position that occurs on this round $\ell$.
We define $m(G)$ to be the maximum of $\sum_{j\ge \ell} \delta(j)$ that Lister can achieve when starting the game from this position $G$.
It then suffices to prove that in the original game, $\Delta(\ell-1)\le -m(G)$ for each such position.

As an example, consider beginning a game on $G_{2,2,2}$.
If Lister marks all six vertices, then $e(1)=2$.
Painter removes two vertices and $\delta(1)=2$.
In the remaining copy of $P_4$, suppose Lister marks all four vertices.
Painter, following Rule 3, removes two vertices, and $\delta(2)=1$.
In the remaining position $2K_1$,
we have $\delta(k)=0$ for $k>2$ no matter how Lister plays, so $m(G_{2,2,2})\ge3$.
In fact, $m(G_{2,2,2})=3$, which can be verified by hand or with computer assistance.

\section{Proof of Theorem~\ref{thm:main}}\label{sec:proof}

As outlined in Section~\ref{sec:setup},
we first characterize all positions $G$ where $\delta(\ell)>0$ for some round $\ell$.
Towards this goal, we begin by determining all positions in which $e(\ell)>0$.
Then we show that if any such position is reached, then $\Delta(k)\le 0$ for all $k\ge1$.

\begin{lem}\label{lem:ebound}
In every round $k$, $0\le e(k)\le 2$.
\end{lem}
\begin{proof}
By definition $e(k)\ge0$.
Since $D_k$ is nonempty, suppose without loss of generality that $e_1(k)=0$.

Suppose $e_2(k)=|M_{k,2}|>0$.
Then $|D_k|\le2$.
Let $v \in M_{k,2}$.
Since $v$ is not removed, it is adjacent to some vertex $u \in D_k$.
No vertex in row $2$ is removed, so $u$ is in the same column as $v$ but in a different row.
Each $v \in M_{k,2}$ has an distinct $u \in D_k$ because all such pairs are in distinct columns.
Since $|D_k|\le 2$, this implies $e_2(k) \le |M_{k,2}| \le 2$. 

Now suppose both $e_2(k)>0$ and $e_3(k)>0$.
Let $u \in M_{k,2}$ and $v \in M_{k,3}$.
Then $u$ and $v$ both have a neighbor in row 1 that is being removed.
Since only one vertex is removed from row 1, that must be the same vertex.
Thus $u$ and $v$ are in the same column.
Since $u$ and $v$ were arbitrary, this requires $e_2(k)=e_3(k)=1$.
\end{proof}

When all three vertices of a column a present, it is a \emph{full column}.
When no vertices of a column remain, we refer to that now-empty column as an \emph{empty column}.
When a column has at least one vertex present, it is a \emph{nonempty column}.

\begin{lem}\label{lem:ecases}
Suppose $\ell$ is a round in the game in which $e(\ell)>0$.
Then the marked set must fall into one of the following cases:
\begin{enumerate}
\item If $|D_\ell|=1$, then $M_\ell$ is a subset of exactly one column with $e(\ell)=|M_\ell|-1$.
\item If $|D_\ell|=2$, then $M_\ell$ is a subset spanning exactly 2 columns or $M_\ell$ induces $G_{q,1,1}$ for some $q\ge3$ with $e(\ell)=1$.
\end{enumerate}
\end{lem}
\begin{proof}
Note that if $|D_\ell|=3$, then $e(\ell)=0$ since a vertex is removed from each row.

We prove the contrapositive of the first statement.
Suppose $M_\ell$ contains vertices in more than 1 column.
If $M_\ell$ is a subset of a single row, then a vertex from that row is removed and $e(\ell)=0$.
Otherwise, Painter can remove at least two vertices.
We also have $e(\ell)=|M_\ell|-1$.

Now suppose $|D_\ell|=2$.
Then $M_\ell$ must contain vertices from at least two columns.
Also, $M_\ell$ spans all three rows and there exists only one row $i$ where $e_i(\ell)>0$.
Suppose $M_\ell$ spans more than 2 columns.
We prove that $M_\ell$ induces $G_{q,1,1}$ for some $q\ge3$.
Let $m_i=|M_{\ell,i}|$.
Relabel the rows so that $m_1\ge m_2\ge m_3$.
By assumption $m_1\ge 3$ and $m_3\ge1$.
If $m_2\ge2$, then Painter would have removed a third vertex.
Hence $m_2=1$ and $M_\ell$ induces $G_{q,1,1}$ for some $q\ge3$.
In this case $e(\ell)=1$.
\end{proof}

In the case when $|D_\ell|=2$ and $M_\ell$ spans exactly two columns, $e(\ell)\in\set{1,2}$ by Lemma~\ref{lem:ebound}.
Thus to achieve the maximum of $e(\ell)=2$, the marked set must either be a single full column,
or be a subset of exactly two columns.

Lister cannot achieve $\delta(\ell)>0$ on copies of $P_4$ that span more than two columns.
Thus we define $P^*_4$ to be a position that induces a $P_4$ in which all four vertices span exactly two columns.
For $q\ge2$, define $G^*_q$ to be $G_{q,1,1}$ with the ``corner'' removed (i.e. $K_{q-1}+K_2$).
Some positions that we need to consider have vertices removed 
In positions where a row has two vertices,
but the rightmost vertex is the only vertex in its column,
we use the subscript $2^*$ in the notation $G_{r,s,t}$.
For example, we can describe the graph in Figure~\ref{fig:negdelta} as $G_{4,4,2^*}$.

\begin{lem}\label{lem:dcases}
Suppose $\ell$ is a round in the game in which $\delta(\ell)>0$.
Then the position at the start of the round is one of the following:
\begin{enumerate}[label=Type-\arabic*:, leftmargin=2cm]
\item $G_{3,2,2}$, $G_{2,2,2}$, $G_{2,2,1}$, $G_{2,1,1}$, $G_{1,1,1}$, $G_{2^*,2^*,1}$, $G_{2,2,2^*}$, and $G_{2^*, 2^*, 2^*}$
\item $G_{1,1,0}$, $P^*_4$, $G_{q,1,1}$ with $q\ge 3$, and $G^*_q$ with $q\ge2$
\end{enumerate}
\end{lem}

\begin{proof}
Achieving $\delta(\ell)>0$ requires $e(\ell)>0$, so we consider cases based on Lemma~\ref{lem:ecases}.

Case 1: Suppose $M_\ell$ is a subset of exactly one column.
Without loss of generality, suppose the removed vertex is from row 1.

Case 1(a): $|M_\ell|=3$.
By Rule 2, Painter removes the vertex from $M_\ell$ with highest degree, so $n_1(\ell)\ge n_2(\ell)$ and $n_1(\ell)\ge n_3(\ell)$.
Then $e(\ell)=2$ and $b(\ell) = n_1(\ell) - 1$.
Thus $\delta(\ell)>0$ requires $n_1(\ell)\le 2$, which also implies $n_2(\ell)\le2$ and $n_3(\ell)\le 2$.
Hence the possible positions are subgraphs, though not necessarily induced, of $G_{2,2,2}$ that contain at least one full column:
$G_{2,2,2}$, $G_{2,2,1}$, $G_{2,1,1}$, $G_{1,1,1}$, $G_{2^*,2^*,1}$, $G_{2,2,2^*}$, $G_{2^*, 2^*, 2^*}$.

% G_222, G_221, G_211, G_111, G_221-e, G222-2e, G_222-3e
Case 1(b): $|M_\ell|=2$.
Suppose the other marked vertex is in row 2.
By Rule 2, we have $n_1(\ell) \ge n_2(\ell)$.
Then $e(\ell)=1$ and $b(\ell) = n_1(\ell) - 1$.
Thus $\delta(\ell)>0$ requires $n_1(\ell)=1$ and thus $n_2(\ell)=1$ with $n_3(\ell)$ unconstrained.
The possible positions are $G_{q,1,1}$ with $q\ge0$, and $G^*_q$ with $q\ge 2$.

Case 2: $M_\ell$ induces $G_{q,1,1}$ for some $t\ge3$.
Without loss of generality, suppose $|M_{\ell,1}|=t$, $|M_{\ell,2}|=|M_{\ell,3}|=1$ with Painter removing a vertices from rows 1 and 2.
Then $e(\ell)=e_3(\ell)=1$ from Lemma~\ref{lem:ecases}, so achieving $\delta(\ell)>0$ requires $b(\ell)=0$.
Thus $n_1(\ell)=t$ and $n_2(\ell)=1$.
By Rule 2, $n_2(\ell)\ge n_3(\ell)$, and the only possible position is $G_{q,1,1}$ itself.

Case 3: $M_\ell$ is a subset of exactly two columns.
We consider cases on $|M_\ell|$.

Case 3(a): $|M_\ell|<4$. Since $M_\ell$ spans two columns there are at most two vertices marked in any column, so $e(\ell)=0$.

Case 3(b): $|M_\ell|=4$.
If $M_\ell$ consists of two vertices in each of two rows, then $e(\ell)=0$.
If $M_\ell$ contains a full column, then $M_\ell$ induces $G_{2,1,1}$, which was covered by Case 2 above.
The only other possibility is when $M_\ell$ induces $P^*_4$ with two vertices from row 1,
and one vertex from each of rows 2 and 3.
Up to symmetry, either the two removed vertices are from rows 1 and 2 or from rows 2 and 3.

Suppose vertices are removed from rows 1 and 2.
Then $e(\ell)=e_3(\ell)=1$ and in order for $\delta(\ell)>0$ there must be no unmarked vertices in rows 1 and 2.
Since the marked vertex in row 3 was not removed, we have $n_3(\ell) \le n_1(\ell)$ and $n_3(\ell)\le n_2(\ell)$.
Thus there are no unmarked vertices in row 3, either, which implies that the position was $P^*_4$ itself.

Now suppose vertices are removed from rows 2 and 3, which results in $e(\ell)=e_1(\ell)=2$.
Since no vertex is removed from row 1, we have $n_2(\ell)\ge n_1(\ell)\ge2$ and $n_3(\ell)\ge n_1(\ell)\ge2$.
This implies $b(\ell)\ge2$, which means no position in this case results in $\delta(\ell)>0$.

Case 3(c): $|M_\ell|=5$.
Suppose $M_\ell$ contains two vertices in rows 1 and 2 and one vertex in row 3.
Assume $n_1(\ell)\ge n_2(\ell)$.
Suppose $e(\ell)=1$, then there are no unmarked vertices in rows 1 and 2.
Also, since no vertex in row 3 is removed, we know $n_3(\ell)\le n_2(\ell)\le n_1(\ell)$.
Thus the possible positions are $G_{2,2,2}$ and $G_{2,2,1}$.

Case 3(d): $|M_\ell|=6$.
Thus $M_\ell$ consists of exactly two full columns.
Assume $n_1(\ell)\ge n_2(\ell)\ge n_3(\ell)$.
Then the removed vertices are from rows 1 and 2 and $e(\ell)=2$.
Then $b(\ell)=n_1(\ell)+n_2(\ell)-4$.
The possible positions for $\delta(\ell)>0$ are $G_{3,2,2}$ and $G_{2,2,2}$.
\end{proof}

We will refer to the graphs listed as ``Type-1'' above as \emph{Type-1 positions}
when they arise during the game played on $G_{r,s,t}$.
When $r\ge 5$, these graphs all have at least one full column and at least one empty column.
The following lemma uses this property to guarantee $\delta(\ell)<0$.

\begin{lem}\label{lem:colremove}
Suppose the game on $G_{r,s,t}$ is played and that on some round $\ell$,
the last vertex is removed from a column.
If there still remains a full column elsewhere in the graph,
then $\delta(\ell) \le -1$.
Furthermore, if two such vertices are removed in the same round, then $\delta(\ell)\le -2$.
\end{lem}

\begin{proof}
Let $F$ denote the set of vertices that are the final vertices in their respective columns.
Suppose on round $\ell$, some $v \in F$ is removed.
Reindex the columns so that column 1 is a full column that remains at the end of the round.
Let $u$ denote the vertex in column 1 from the same row as $v$.
Since $d(u)>d(v)$ and Painter did not remove a vertex from column 1, we conclude $u \notin M_\ell$.
Thus if $v$ is in row $i$, then $b_i(\ell)\ge1$,
and this holds for multiple such $v$ in distinct rows.

First suppose $e(\ell)=0$,
then $\delta(\ell)\le-1$ when $|F\cap D_\ell|=1$,
and $\delta(\ell)\le-2$ when $|F\cap D_\ell|=2$.

Now suppose $e(\ell)>0$.
By Lemma~\ref{lem:ecases},
this requires $M_\ell$ to span exactly two columns or $M_\ell$ induces $G_{q,1,1}$ for some $q\ge3$.
If $M_\ell$ spans exactly two column,
then one of the column contains only $v$ and the other column will contain a vertex that is removed.
Thus neither column can be the full column that remains at the end of the round.
If $M_\ell$ induces $G_{q,1,1}$, the same reasoning implies that the full column is unmarked.
In either case, $e(\ell)=1$, but $b(\ell)\ge2$, and thus $\delta(\ell)\le-1$.
Also, neither of these cases is possible when $|F\cap D_\ell|>1$.
\end{proof}

The $m(G)$ values for each position in Lemma~\ref{lem:dcases}
were first computed by hand and then verified using the SageMath code in Appendix~\ref{sec:code}.
The details of these computations are not difficult, but,
due to the many separate cases, are omitted for brevity.

For use in the upcoming lemmas, we include the number of nonempty columns in Figure~\ref{fig:m}.
To use the assumption $r\ge 5$, we used a computer search (see Appendix~\ref{sec:code}) to verify Theorem~\ref{thm:main} for $G_{r,s,t}$ with $t\le s \le r \le 5$
when Painter follows the strategy in Remark~\ref{rem:painter}.

\begin{figure}
\centering
\begin{tabular}{l|l|c|c}
\hline
Type & Position & $m(G)$ & Nonempty columns \\
\hline
Type-1 & $G_{1,1,1}$ & 3 & 1 \\
&$G_{2,1,1}$ & 2 & 2 \\
&$G_{2,2,1}$ & 2 & 2 \\
&$G_{2^*,2^*,1}$ & 2 & 3 \\
&$G_{2,2,2}$ & 3 & 2 \\
&$G_{2,2,2^*}$ & 1 & 3 \\
&$G_{2^*,2^*,2^*}$ & 1 & 4 \\
&$G_{3,2,2}$ & 1 & 3 \\
\hline
Type-2&$G_{1,1,0}$ & 1 & 1\\
&$P^*_4$ & 1 & 2\\
&$G_{q,1,1}$ with $q\ge3$ & 1 & $q$ \\
&$G^*_q$ with $q\ge2$ & 1 & $q$ \\
\hline
\end{tabular}
\caption{$m(G)$ values for each position in Lemma~\ref{lem:dcases}}
\label{fig:m}
\end{figure}

\begin{lem}\label{lem:type1}
Suppose the initial position of the game is $G_{r,s,t}$ with $r\ge 5$.
Suppose that the first position from Figure~\ref{fig:m} encountered during the game is a Type-1 position.
Then $\Delta(k) \le 0$ for all $k\ge 1$.
\end{lem}
\begin{proof}
In each of the Type-1 positions, Figure~\ref{fig:m} lists the associated $m(G)$ value, as well as the number of nonempty columns.
Let $r\ge 5$, and suppose $G$ is a Type-1 position that is reached on round $\ell$.
Let $c$ be the number of nonempty columns in $G$.
Thus there are $r-c$ empty columns.
Let $R$ be the indices for the rounds in which the last vertex is removed for these $r-c$ columns.
Then Lemma~\ref{lem:colremove} implies that $\sum_{i\in R}\delta(i)\le-(r-c)$.

Since $\ell$ is the earliest round in which $\delta(\ell)>0$,
we have $\Delta(\ell-1)\le -(r-c)$.
Thus $\sum_{k\ge1}\delta(k)\le m(G)-(r-c)$.
All Type-1 positions in Figure~\ref{fig:m} satisfy $m(G)-(r-c)\le0$ when $r\ge5$.
This implies $\Delta(k)\le0$ for all $k\ge \ell$.
\end{proof}

The use of Lemma~\ref{lem:colremove} requires both an empty column and a remaining full column,
which the \emph{Type-2 positions} from Figure~\ref{fig:m} lack.
Thus we consider each Type-2 position separately.
In each case, we follow the setup outlined in Section~\ref{sec:setup}
of considering the earliest round $\ell$ in which $\delta(\ell)>0$ and showing $\Delta(\ell-1)\le -m(G)$.

\begin{lem}\label{lem:G110}
Suppose the initial position of the game is $G_{r,s,t}$ with $r\ge 5$.
Suppose that the first position from Figure~\ref{fig:m} encountered during the game is $G_{1,1,0}$.
Then $\Delta(k) \le 0$ for all $k\ge 1$.
\end{lem}
\begin{proof}
Suppose this position occurs on round $\ell$.
By minimality, we may assume $\delta(k)\le0$ for all $k<\ell$.
We will prove $\delta(\ell-1)\le-1$.
Since $m(G_{1,1,0})=1$, this implies $\Delta(k)\le0$ for all $k\ge1$.
Consider cases based on $|D_{\ell-1}|$.

Case 1: $|D_{\ell-1}|=1$.
The position on round $\ell-1$ is $G_{1,1,1}$, $G^*_2$, or $G_{2,1,0}$.
Since $G_{1,1,1}$ and $G^*_2$ appear in Figure~\ref{fig:m},
the minimality of $\ell$ implies that these positions cannot occur on round $\ell-1$.
For $G_{2,1,0}$, the removed vertex is the only marked vertex,
otherwise Painter would have removed the vertex of degree 2.
Thus $\delta(\ell-1)=-1$.

Case 2: $|D_{\ell-1}|=2$.
The position on round $\ell-1$ is $G_{2,1,1}$, $G_{2^*,2^*,0}$, or $P_3+K_1$.
The latter position requires a disconnected marked set, so it cannot occur on round $\ell-1$.
Also $G_{2,1,1}$ appears in Figure~\ref{fig:m}, so it also does not occur on round $\ell-1$.
The only connected marked set possible in $G_{2^*,2^*,0}$ includes all vertices,
and Painter would have removed a vertex of degree 2 instead of two leaves.

Case 3: $|D_{\ell-1}|=3$.
The only position on round $\ell-1$ that does not require a disconnected marked set is $G_{2^*,2^*,1}$,
which cannot occur by the minimality of $\ell$.
\end{proof}

In Figure~\ref{fig:p4cases}, and in subsequent figures for Lemmas~\ref{lem:Gs11} and \ref{lem:Gs},
we use the convention that open circles and their incident dashed edges
are the vertices and edges that were removed on round $\ell-1$.
When referring to vertices, we will use variable names containing $x$, $y$, and $z$
to refer to vertices in row 1, 2, and 3, respectively.
When a subscript is used for a vertex, it refers to the column number for that vertex.

\begin{lem}\label{lem:p4}
Suppose the initial position of the game is $G_{r,s,t}$ with $r\ge 5$.
Suppose that the first position from Figure~\ref{fig:m} encountered during the game is $P^*_4$.
Then $\Delta(k) \le 0$ for all $k\ge 1$.
\end{lem}
\begin{proof}
Suppose this position occurs on round $\ell$.
The structure of $G_{r,r,r}$ guarantees that reaching a position of $P^*_4$ requires two vertices in one row,
and one vertex in the other two rows, with the whole position spanning two columns of the original graph.
Relabel the rows and columns so that vertices of $P^*_4$ are in the first two columns with two vertices from row 1,
the vertex in row 2 is in column 2, and the vertex in row 3 is in column 1 (see the solid vertices and edges in Figure~\ref{fig:p4cases}).

\begin{figure}
\centering
\begin{subfigure}[b]{0.15\textwidth}
\centering
\begin{tikzpicture}[scale=0.5]
\node[vtx] (v1) at (0,0) {};
\node[vtx] (v2) at (1,0) {};
\node[open] (v3) at (2,0) {};
\node[vtx] (c1) at (0,-2) {};
\node[vtx] (c2) at (1,-1) {};
\draw (v1) to (v2);
\draw (v1) to (c1);
\draw (v2) to (c2);
\draw[dashed,bend left] (v1) to (v3);
\draw[dashed] (v2) to (v3);
\end{tikzpicture}
\caption{}
\label{fig:p4case1}
\end{subfigure}
\hfill
\begin{subfigure}[b]{0.3\textwidth}
\centering
\begin{tikzpicture}[scale=0.5]
\node[vtx] (v1) at (0,0) {};
\node[vtx] (v2) at (1,0) {};
\node[open] (v3) at (2,0) {};
\node[open] (v4) at (3,-1) {};
\node[vtx] (c1) at (0,-2) {};
\node[vtx] (c2) at (1,-1) {};
\draw (v1) to (v2);
\draw (v1) to (c1);
\draw (v2) to (c2);
\draw[dashed,bend left] (v1) to (v3);
\draw[dashed] (v2) to (v3);
\draw[dashed] (c2) to (v4);
\end{tikzpicture}
\hfill
\begin{tikzpicture}[scale=0.5]
\node[vtx] (v1) at (0,0) {};
\node[vtx] (v2) at (1,0) {};
\node[open] (v3) at (3,-2) {};
\node[open] (v4) at (2,-1) {};
\node[vtx] (c1) at (0,-2) {};
\node[vtx] (c2) at (1,-1) {};
\draw (v1) to (v2);
\draw (v1) to (c1);
\draw (v2) to (c2);
\draw[dashed] (c1) to (v3);
\draw[dashed] (c2) to (v4);
\end{tikzpicture}
\caption{}
\label{fig:p4case2}
\end{subfigure}
\hfill
\begin{subfigure}[b]{0.3\textwidth}
\centering
\begin{tikzpicture}[scale=0.5]
\node[vtx] (v1) at (0,0) {};
\node[vtx] (v2) at (1,0) {};
\node[vtx] (v3) at (0,-2) {};
\node[vtx] (v4) at (1,-1) {};
\node[open] (x1) at (2,0) {};
\node[open] (x2) at (0,-1) {};
\node[open] (x3) at (3,-2) {};
\draw (v1) to (v2);
\draw[bend right] (v1) to (v3);
\draw[dashed] (v2) to (x1);
\draw[dashed] (v1) to (x2);
\draw[dashed] (x2) to (v3);
\draw[dashed] (v3) to (x3);
\draw (v2) to (v4);
\draw[dashed] (x2) to (v4);
\draw[dashed,bend left] (v1) to (x1);
\end{tikzpicture}
\hfill
\begin{tikzpicture}[scale=0.5]
\node[vtx] (v1) at (0,0) {};
\node[vtx] (v2) at (1,0) {};
\node[vtx] (v3) at (0,-2) {};
\node[vtx] (v4) at (1,-1) {};
\node[open] (x1) at (2,0) {};
\node[open] (x2) at (3,-1) {};
\node[open] (x3) at (4,-2) {};
\draw (v1) to (v2);
\draw (v1) to (v3);
\draw[dashed] (v2) to (x1);
\draw[dashed,bend left] (v1) to (x1);
\draw[dashed] (v3) to (x3);
\draw (v2) to (v4);
\draw[dashed] (x2) to (v4);
\end{tikzpicture}
\caption{}
\label{fig:p4case3}
\end{subfigure}
\caption{Lemma~\ref{lem:p4} Positions}
\label{fig:p4cases}
\end{figure}

We consider all possible positions and connected marked sets on round $\ell-1$ that result in $P^*_4$ on round $\ell$.
Since $\ell$ is the earliest round in which a position from Figure~\ref{fig:m} is reached, $\delta(k)\le0$ for all $k<\ell$.
We will show that $\delta(\ell-1)\le -1$, which implies $\sum_{k\ge1}\delta(k)=\sum_{k=1}^{\ell-1}\delta(k) + \sum_{k\ge \ell}\delta(k)\le -1 + m(P^*_4)=0$.

We consider cases based on how many vertices were removed in round $\ell-1$.
In each case, we consider the possible positions on round $\ell-1$, as well as possible connected marked sets.
Figure~\ref{fig:p4cases} shows the positions on round $\ell-1$ that can't be described by previously defined notation.
The vertices marked with open circles and dashed edges represent what is removed by Painter in round $\ell-1$,
leaving the vertices and edges of $P^*_4$ on round $\ell$.

Case (a): $|D_{\ell-1}|=1$.
Up to isomorphism, there are three possible positions on round $\ell-1$: $G_{2,2,1}$, $P_5$, or the position in Figure~\ref{fig:p4case1}.
Since $G_{2,2,1}$ appears in Figure~\ref{fig:m},
the minimality of $\ell$ implies that this position cannot occur on round $\ell-1$.
In the remaining positions, only one vertex is removed and that vertex has strictly lower degree than its neighbors,
which can only happen if it is the only vertex marked.
This results in $\delta(\ell-1)\le -1$.

Case (b): $|D_{\ell-1}|=2$.
Up to isomorphism, there are five possible positions on round $\ell-1$:
$G_{3,2,1}$, $G_{2,2,2}$, $G_{2,2,2^*}$, and the two positions shown in Figure~\ref{fig:p4case2}.
Since $G_{2,2,2}$ and $G_{2,2,2^*}$ appear in Figure~\ref{fig:m},
the minimality of $\ell$ implies that this position cannot occur on round $\ell-1$.
In the case of $G_{3,2,1}$, every marked set results in either $\delta(\ell-1)\le-1$
or Painter removing a different set of vertices and not creating $P^*_4$.

In the positions in Figure~\ref{fig:p4case2}, there must exist a path of marked vertices
connecting the two vertices removed on round $\ell-1$ to leave $P^*_4$. 
Since at least one of the removed vertices has degree 1,
this violates Rule 2 for Painter, who would have removed a neighbor instead.

Case (c): $|D_{\ell-1}|=3$.
Up to isomorphism, there are three possible positions on round $\ell-1$:
$G_{3,2,2}$ and the two positions shown in Figure~\ref{fig:p4case3}.
Since $G_{3,2,2}$ appears in Figure~\ref{fig:m}, this position cannot occur on round $\ell-1$.
In the remaining two cases, every marked set results in either $\delta(\ell-1)\le -1$
or Painter removing a different set of vertices.
\end{proof}

\begin{lem}\label{lem:Gs11}
Suppose the initial position of the game is $G_{r,s,t}$ with $r\ge 5$.
Suppose that the first position from Figure~\ref{fig:m} encountered during the game is $G_{q,1,1}$ with $q\ge3$.
Then $\Delta(k) \le 0$ for all $k\ge 1$.
\end{lem}
\begin{proof}
Suppose this position occurs on round $\ell$.
By minimality, we may assume $\delta(k)\le 0$ for all $k<\ell$.
We will prove $\delta(j)\le-1$ for some $j<\ell$.
Since $m(G_{q,1,1})=1$, this implies $\Delta(k)\le0$ for all $k\ge1$.

Reindex the rows of this position so that the $q$ vertices are in row 1,
and reindex the columns so that column 1 is full.
Suppose $q<r$.
Since there is a full column and at least one empty column,
Lemma~\ref{lem:colremove} implies that there exists some earlier round $k$ in which $\delta(k)<0$.

Now assume $q=r$, which implies that at most two vertices were removed on round $\ell-1$.
\begin{figure}
\centering
\begin{subfigure}{0.45\textwidth}
\centering
\begin{tikzpicture}

% 1. Define Coordinates and Nodes in one step
\node[vtx, label={[vlabel]below right:$x_1$}] (d1) at (0,0) {};
\node[vtx,  label={[vlabel]below right:$x_2$}] (t1) at (1,0) {};
\node (c1) at (2,0) {$\cdots$};
\node[vtx,  label={[vlabel]below right:$x_{s-1}$}] (t3) at (3,0) {};
\node[vtx,  label={[vlabel]below right:$x_s$}] (t4) at (4,0) {};

\node[vtx,  label={[vlabel]below right:$y$}] (c2) at (0,-1) {};
\node[vtx,  label={[vlabel]below right:$z$}] (c3) at (0,-2) {};

\node[open, label={[vlabel]below right:$y'$}] (d2) at (1,-1) {};

% 2. Solid Edges (Drawn center-to-center to avoid gaps)
\draw (t3) -- (t4);
\draw (c2) -- (c3);

% Backbone extensions toward the dots
\coordinate (mid) at (1,0);
\draw (t3) -- ($(mid)+(1.4,0)$);

% 3. Multi-edges using loops for cleaner code
\foreach \h in {0,1,2} {
    \draw (t1) to [out=40+5*\h, in=180] ($(mid)+(0.8,.3+\h/10-.05)$);
    \draw (t4) to [out=155-5*\h, in=0] ($(mid)+(1.4,.3 + \h/10)$);
    \draw (t3) to [out=140-5*\h, in=0] ($(mid)+(1.2,.3 + \h/10 -0.05)$);
    \draw (d1) to [out=25+5*\h, in=180] ($(mid)+(0.6,.3 + \h/10)$);
}

\draw (1,0)--(1.6,0);
\draw (d1) -- (t1);
\draw (d1) -- (c2);
\draw[bend right] (d1) to (c3);
\draw[dashed] (d2) -- (t1);
\draw[dashed] (d2) -- (c2);

\end{tikzpicture}
\caption{}
\label{fig:s11case1}
\end{subfigure}%
\begin{subfigure}{0.45\textwidth}
\centering
\begin{tikzpicture}

% 1. Define Coordinates and Nodes in one step
\node[vtx, label={[vlabel]below right:$x_1$}] (d1) at (0,0) {};
\node[vtx,  label={[vlabel]below right:$x_2$}] (t1) at (1,0) {};
\node[vtx,  label={[vlabel]below right:$x_3$}] (t2) at (2,0) {};
\node (c1) at (3,0) {$\cdots$};
\node[vtx,  label={[vlabel]below right:$x_{s-1}$}] (t3) at (4,0) {};
\node[vtx,  label={[vlabel]below right:$x_s$}] (t4) at (5,0) {};

\node[vtx,  label={[vlabel]below right:$y$}] (c2) at (0,-1) {};
\node[vtx,  label={[vlabel]below right:$z$}] (c3) at (0,-2) {};

\node[open, label={[vlabel]below right:$y'$}] (d2) at (1,-1) {};
\node[open, label={[vlabel]below right:$z'$}] (d3) at (2,-2) {};

% 2. Solid Edges (Drawn center-to-center to avoid gaps)
\draw (t1) -- (t2);
\draw (t3) -- (t4);
\draw (c2) -- (c3);

% Backbone extensions toward the dots
\coordinate (mid) at (2,0);
\draw (t2) -- ($(mid)+(0.6,0)$);
\draw (t3) -- ($(mid)+(1.4,0)$);

% 3. Multi-edges using loops for cleaner code
\foreach \h in {0,1,2} {
    \draw (t1) to [out=25+5*\h, in=180] ($(mid)+(0.6,.3+\h/10)$);
    \draw (t2) to [out=40+5*\h, in=180] ($(mid)+(0.8,.3 + \h/10 -.05)$);
    \draw (t4) to [out=155-5*\h, in=0] ($(mid)+(1.4,.3 + \h/10)$);
    \draw (t3) to [out=140-5*\h, in=0] ($(mid)+(1.2,.3 + \h/10 -0.05)$);
    \draw (d1) to [out=20+5*\h, in=180] ($(mid)+(0.4,.5 + \h/10)$);
}

\draw (d1) -- (t1);
\draw (d1) -- (c2);
\draw[bend right] (d1) to (c3);
\draw[dashed] (d2) -- (t1);
\draw[dashed] (d2) -- (c2);
\draw[dashed] (d3) -- (t2);
\draw[dashed] (d3) -- (c3);

\end{tikzpicture}
\caption{}
\label{fig:s11case2}
\end{subfigure}

\caption{Lemma~\ref{lem:Gs11} Cases}
\label{fig:s11}
\end{figure}

Case 1: $|D_{\ell-1}|=1$.
Without loss of generality, the removed vertex $y'$ is in row 2 and column 2.
Then $M_{\ell-1}=\set{y'}$ since Painter would have removed either neighbor of $y'$ if it was marked.
Thus $\delta(\ell-1)\le-1$.

Case 2: $|D_{\ell-1}|=2$.
The removed vertices $y'$ and $z'$ are from distinct rows and distinct columns.
Any marked set containing $y'$ and $z'$ must contain vertices from row 1 or column 1.
Following Rules 2 and 3, for any such marked set Painter would have removed vertices other than $\set{y',z'}$.
\end{proof}

In any position of the game, there are two types of edges.
\emph{Horizontal} edges connect vertices from the same row,
and \emph{vertical} edges connect vertices from the same column.

\begin{lem}\label{lem:Gs}
Suppose the initial position of the game is $G_{r,s,t}$ with $r\ge 5$.
Suppose that the first position from Figure~\ref{fig:m} encountered during the game is $G^*_q$ with $q\ge2$.
Then $\Delta(k) \le 0$ for all $k\ge 1$.
\end{lem}
\begin{proof}
Suppose this position occurs on round $\ell$.
We consider all possible positions and connected marked sets
on round $\ell-1$ that result in $G^*_q$ on round $\ell$.
By minimality, we may assume $\delta(k)\le 0$ for all $k<\ell$.
We will prove $\delta(\ell-1)\le-1$ or that a given position cannot be reached
when Lister is marking connected sets and Painter is following the three rules.
Since $m(G^*_q)=1$, this implies $\Delta(k)\le0$ for all $k\ge1$.

Reindex the rows and columns to agree with Figures~\ref{fig:gscase2} and~\ref{fig:gscase3}.
That is row 1 contains $q-1$ vertices $x_2,\dots, x_q$
and with column 1 having $y$ in row 2 and $z$ in row 3.
Consider cases based on $|D_{\ell-1}|$.
Deleted vertices will be referred to as $x', y'$, and $z'$
with the letter matching the corresponding row.

Case 1: $|D_{\ell-1}|=1$.
If the removed vertex is from row 1, then the position on round $\ell-1$ was $G_{q,1,1}$ or $G^*_{q+1}$,
which contradicts the minimality of $\ell$.
Otherwise, by symmetry we may assume the removed vertex is $y'$ from row 2.
If $y'$ is from a column $c$ with $c>q$, then $M_{\ell-1}=\set{y'}$ and $\delta(\ell-1)=-1$.
So assume $y'$ is from a column $c$ where $2\le c \le q$.
If $s=2$, then this position is $P^*_4$, which cannot occur on round $\ell-1$ by the minimality of $\ell$.
For $q\ge3$, if any vertex besides $y'$ is marked,
then Painter would have removed a neighbor of $y'$ according to either Rule 2 or Rule 3.
Thus $y$ is not marked and $\delta(\ell-1)=-1$.

\begin{figure}
\centering
\begin{subfigure}{0.45\textwidth}
\centering
\begin{tikzpicture}[scale=.8]

\node[vtx,  label={[vlabel]below right:$x_2$}] (t1) at (1,0) {};
\node[vtx,  label={[vlabel]below right:$x_3$}] (t2) at (2,0) {};
\node (c1) at (3,0) {$\cdots$};
\node[vtx,  label={[vlabel]below right:$x_{s-1}$}] (t3) at (4,0) {};
\node[vtx,  label={[vlabel]below right:$x_s$}] (t4) at (5,0) {};

\node[vtx,  label={[vlabel]below right:$y$}] (c2) at (0,-1) {};
\node[vtx,  label={[vlabel]below right:$z$}] (c3) at (0,-2) {};

\node[open, label={[vlabel]below right:$x'$}] (d1) at (0,0) {};
\node[open, label={[vlabel]below right:$y'$}] (d2) at (1,-1) {};

\draw (t1) -- (t2);
\draw (t3) -- (t4);
\draw (c2) -- (c3);

\coordinate (mid) at (2,0);
\draw (t2) -- ($(mid)+(0.6,0)$);
\draw (t3) -- ($(mid)+(1.4,0)$);

\foreach \h in {0,1,2} {
    \draw (t1) to [out=25+5*\h, in=180] ($(mid)+(0.6,.3+\h/10)$);
    \draw (t2) to [out=40+5*\h, in=180] ($(mid)+(0.8,.3 + \h/10 -.05)$);
    \draw (t4) to [out=155-5*\h, in=0] ($(mid)+(1.4,.3 + \h/10)$);
    \draw (t3) to [out=140-5*\h, in=0] ($(mid)+(1.2,.3 + \h/10 -0.05)$);
    \draw[dashed] (d1) to [out=20+5*\h, in=180] ($(mid)+(0.4,.5 + \h/10)$);
}

\draw[dashed] (d1) -- (t1);
\draw[dashed] (d1) -- (c2);
\draw[bend right, dashed] (d1) to (c3);
\draw[dashed] (d2) -- (t1);
\draw[dashed] (d2) -- (c2);

\end{tikzpicture}
\caption{}
\label{fig:gscase2a}
\end{subfigure}%
\begin{subfigure}{0.45\textwidth}
\centering
\begin{tikzpicture}[scale=.8]

\node[vtx,  label={[vlabel]below right:$x_2$}] (t1) at (1,0) {};
\node[vtx,  label={[vlabel]below right:$x_3$}] (t2) at (2,0) {};
\node (c1) at (3,0) {$\cdots$};
\node[vtx,  label={[vlabel]below right:$x_{s-1}$}] (t3) at (4,0) {};
\node[vtx,  label={[vlabel]below right:$x_s$}] (t4) at (5,0) {};

\node[vtx,  label={[vlabel]below right:$y$}] (c2) at (0,-1) {};
\node[vtx,  label={[vlabel]below right:$z$}] (c3) at (0,-2) {};

\node[open, label={[vlabel]below right:$x'$}] (d1) at (0,0) {};
\node[open, label={[vlabel]below right:$y'$}] (d2) at (6,-1) {};

\draw (t1) -- (t2);
\draw (t3) -- (t4);
\draw (c2) -- (c3);

\coordinate (mid) at (2,0);
\draw (t2) -- ($(mid)+(0.6,0)$);
\draw (t3) -- ($(mid)+(1.4,0)$);

\foreach \h in {0,1,2} {
    \draw (t1) to [out=25+5*\h, in=180] ($(mid)+(0.6,.3+\h/10)$);
    \draw (t2) to [out=40+5*\h, in=180] ($(mid)+(0.8,.3 + \h/10 -.05)$);
    \draw (t4) to [out=155-5*\h, in=0] ($(mid)+(1.4,.3 + \h/10)$);
    \draw (t3) to [out=140-5*\h, in=0] ($(mid)+(1.2,.3 + \h/10 -0.05)$);
    \draw[dashed] (d1) to [out=20+5*\h, in=180] ($(mid)+(0.4,.5 + \h/10)$);
}

\draw[dashed] (d1) -- (t1);
\draw[dashed] (d1) -- (c2);
\draw[bend right, dashed] (d1) to (c3);
\draw[dashed] (d2) -- (c2);

\end{tikzpicture}
\caption{}
\label{fig:gscase2b}
\end{subfigure}

\vspace{24pt}
\begin{subfigure}{0.45\textwidth}
\centering
\begin{tikzpicture}[scale=.8]

\node[vtx,  label={[vlabel]below right:$x_2$}] (t1) at (1,0) {};
\node[vtx,  label={[vlabel]below right:$x_3$}] (t2) at (2,0) {};
\node (c1) at (3,0) {$\cdots$};
\node[vtx,  label={[vlabel]below right:$x_{s-1}$}] (t3) at (4,0) {};
\node[vtx,  label={[vlabel]below right:$x_s$}] (t4) at (5,0) {};

\node[vtx,  label={[vlabel]below right:$y$}] (c2) at (0,-1) {};
\node[vtx,  label={[vlabel]below right:$z$}] (c3) at (0,-2) {};

\node[open, label={[vlabel]below right:$y'$}] (d1) at (1,-1) {};
\node[open, label={[vlabel]below right:$x'$}] (d2) at (6,0) {};

\draw (t1) -- (t2);
\draw (t3) -- (t4);
\draw (c2) -- (c3);

\coordinate (mid) at (2,0);
\draw (t2) -- ($(mid)+(0.6,0)$);
\draw (t3) -- ($(mid)+(1.4,0)$);

\foreach \h in {0,1,2} {
    \draw (t1) to [out=25+5*\h, in=180] ($(mid)+(0.6,.3+\h/10)$);
    \draw (t2) to [out=40+5*\h, in=180] ($(mid)+(0.8,.3 + \h/10 -.05)$);
    \draw (t4) to [out=155-5*\h, in=0] ($(mid)+(1.4,.3 + \h/10)$);
    \draw (t3) to [out=140-5*\h, in=0] ($(mid)+(1.2,.3 + \h/10 -0.05)$);
    \draw[dashed] (d2) to [out=160-5*\h, in=0] ($(mid)+(1.6,.5 + \h/10)$);
}

\draw[dashed] (d2) -- (t4);
\draw[dashed] (d1) -- (t1);
\draw[dashed] (d1) -- (c2);

\end{tikzpicture}
\caption{}
\label{fig:gscase2c}
\end{subfigure}
\begin{subfigure}{0.45\textwidth}
\centering
\begin{tikzpicture}[scale=.8]

\node[vtx,  label={[vlabel]below right:$x_2$}] (t1) at (1,0) {};
\node[vtx,  label={[vlabel]below right:$x_3$}] (t2) at (2,0) {};
\node (c1) at (3,0) {$\cdots$};
\node[vtx,  label={[vlabel]below right:$x_{s-1}$}] (t3) at (4,0) {};
\node[vtx,  label={[vlabel]below right:$x_s$}] (t4) at (5,0) {};

\node[vtx,  label={[vlabel]below right:$y$}] (c2) at (0,-1) {};
\node[vtx,  label={[vlabel]below right:$z$}] (c3) at (0,-2) {};

\node[open, label={[vlabel]below right:$y'$}] (d1) at (7,-1) {};
\node[open, label={[vlabel]below right:$x'$}] (d2) at (6,0) {};

\draw (t1) -- (t2);
\draw (t3) -- (t4);
\draw (c2) -- (c3);

\coordinate (mid) at (2,0);
\draw (t2) -- ($(mid)+(0.6,0)$);
\draw (t3) -- ($(mid)+(1.4,0)$);

\foreach \h in {0,1,2} {
    \draw (t1) to [out=25+5*\h, in=180] ($(mid)+(0.6,.3+\h/10)$);
    \draw (t2) to [out=40+5*\h, in=180] ($(mid)+(0.8,.3 + \h/10 -.05)$);
    \draw (t4) to [out=155-5*\h, in=0] ($(mid)+(1.4,.3 + \h/10)$);
    \draw (t3) to [out=140-5*\h, in=0] ($(mid)+(1.2,.3 + \h/10 -0.05)$);
    \draw[dashed] (d2) to [out=160-5*\h, in=0] ($(mid)+(1.6,.5 + \h/10)$);
}

\draw[dashed] (d2) -- (t4);
\draw[dashed] (d1) -- (c2);

\end{tikzpicture}
\caption{}
\label{fig:gscase2d}
\end{subfigure}

\vspace{24pt}
\begin{subfigure}{0.45\textwidth}
\centering
\begin{tikzpicture}[scale=.8]

\node[vtx,  label={[vlabel]below right:$x_2$}] (t1) at (1,0) {};
\node[vtx,  label={[vlabel]below right:$x_3$}] (t2) at (2,0) {};
\node (c1) at (3,0) {$\cdots$};
\node[vtx,  label={[vlabel]below right:$x_{s-1}$}] (t3) at (4,0) {};
\node[vtx,  label={[vlabel]below right:$x_s$}] (t4) at (5,0) {};

\node[vtx,  label={[vlabel]below right:$y$}] (c2) at (0,-1) {};
\node[vtx,  label={[vlabel]below right:$z$}] (c3) at (0,-2) {};

\node[open, label={[vlabel]below right:$y'$}] (d1) at (1,-1) {};
\node[open, label={[vlabel]below right:$z'$}] (d2) at (2,-2) {};

\draw (t1) -- (t2);
\draw (t3) -- (t4);
\draw (c2) -- (c3);

\coordinate (mid) at (2,0);
\draw (t2) -- ($(mid)+(0.6,0)$);
\draw (t3) -- ($(mid)+(1.4,0)$);

\foreach \h in {0,1,2} {
    \draw (t1) to [out=25+5*\h, in=180] ($(mid)+(0.6,.3+\h/10)$);
    \draw (t2) to [out=40+5*\h, in=180] ($(mid)+(0.8,.3 + \h/10 -.05)$);
    \draw (t4) to [out=155-5*\h, in=0] ($(mid)+(1.4,.3 + \h/10)$);
    \draw (t3) to [out=140-5*\h, in=0] ($(mid)+(1.2,.3 + \h/10 -0.05)$);
}

\draw[dashed] (d1) -- (t1);
\draw[dashed] (d1) -- (c2);
\draw[dashed] (d2) -- (t2);
\draw[dashed] (d2) -- (c3);

\end{tikzpicture}
\caption{}
\label{fig:gscase2e}
\end{subfigure}
\begin{subfigure}[b]{0.45\textwidth}
\centering
\begin{tikzpicture}[scale=.8]

\node[vtx,  label={[vlabel]below right:$x_2$}] (t1) at (1,0) {};
\node[vtx,  label={[vlabel]below right:$x_3$}] (t2) at (2,0) {};
\node (c1) at (3,0) {$\cdots$};
\node[vtx,  label={[vlabel]below right:$x_{s-1}$}] (t3) at (4,0) {};
\node[vtx,  label={[vlabel]below right:$x_s$}] (t4) at (5,0) {};

\node[vtx,  label={[vlabel]below right:$y$}] (c2) at (0,-1) {};
\node[vtx,  label={[vlabel]below right:$z$}] (c3) at (0,-2) {};

\node[open, label={[vlabel]below right:$y'$}] (d1) at (1,-1) {};
\node[open, label={[vlabel]below right:$z'$}] (d2) at (6,-2) {};

\draw (t1) -- (t2);
\draw (t3) -- (t4);
\draw (c2) -- (c3);

\coordinate (mid) at (2,0);
\draw (t2) -- ($(mid)+(0.6,0)$);
\draw (t3) -- ($(mid)+(1.4,0)$);

\foreach \h in {0,1,2} {
    \draw (t1) to [out=25+5*\h, in=180] ($(mid)+(0.6,.3+\h/10)$);
    \draw (t2) to [out=40+5*\h, in=180] ($(mid)+(0.8,.3 + \h/10 -.05)$);
    \draw (t4) to [out=155-5*\h, in=0] ($(mid)+(1.4,.3 + \h/10)$);
    \draw (t3) to [out=140-5*\h, in=0] ($(mid)+(1.2,.3 + \h/10 -0.05)$);
}

\draw[dashed] (d1) -- (t1);
\draw[dashed] (d1) -- (c2);
\draw[dashed] (d2) -- (c3);

\end{tikzpicture}
\caption{}
\label{fig:gscase2f}
\end{subfigure}

\vspace{24pt}
\begin{subfigure}{0.90\textwidth}
\centering
\begin{tikzpicture}[scale=.8]

\node[vtx,  label={[vlabel]below right:$x_2$}] (t1) at (1,0) {};
\node[vtx,  label={[vlabel]below right:$x_3$}] (t2) at (2,0) {};
\node (c1) at (3,0) {$\cdots$};
\node[vtx,  label={[vlabel]below right:$x_{s-1}$}] (t3) at (4,0) {};
\node[vtx,  label={[vlabel]below right:$x_s$}] (t4) at (5,0) {};

\node[vtx,  label={[vlabel]below right:$y$}] (c2) at (0,-1) {};
\node[vtx,  label={[vlabel]below right:$z$}] (c3) at (0,-2) {};

\node[open, label={[vlabel]below right:$y'$}] (d1) at (6,-1) {};
\node[open, label={[vlabel]below right:$z'$}] (d2) at (7,-2) {};

\draw (t1) -- (t2);
\draw (t3) -- (t4);
\draw (c2) -- (c3);

\coordinate (mid) at (2,0);
\draw (t2) -- ($(mid)+(0.6,0)$);
\draw (t3) -- ($(mid)+(1.4,0)$);

\foreach \h in {0,1,2} {
    \draw (t1) to [out=25+5*\h, in=180] ($(mid)+(0.6,.3+\h/10)$);
    \draw (t2) to [out=40+5*\h, in=180] ($(mid)+(0.8,.3 + \h/10 -.05)$);
    \draw (t4) to [out=155-5*\h, in=0] ($(mid)+(1.4,.3 + \h/10)$);
    \draw (t3) to [out=140-5*\h, in=0] ($(mid)+(1.2,.3 + \h/10 -0.05)$);
}

\draw[dashed] (d1) -- (c2);
\draw[dashed] (d2) -- (c3);

\end{tikzpicture}
\caption{}
\label{fig:gscase2g}
\end{subfigure}

\caption{Lemma~\ref{lem:Gs} Case 2 Positions}
\label{fig:gscase2}
\end{figure}

Case 2: $|D_{\ell-1}|=2$.
The position on round $\ell-1$ is one listed in Figure~\ref{fig:gscase2}.

Case 2(a): When $s=2$ in Figure~\ref{fig:gscase2a}, the position is $G_{2,2,1}$,
which cannot occur on round $\ell-1$ by the minimality of $\ell$.
So we assume $q\ge3$.
If both $x_2$ and $y$ are marked, then Painter removing $\set{x',y'}$ violates Rule 3.
Since Lister marks a connected set, this means that exactly one of $x_2$ or $y$ is marked.
Suppose $x_2$ is marked and $y$ is not marked, then $b(\ell-1)=1 + q - |M_{1,\ell-1}|$.
If $z$ is also marked, then $e(\ell-1)=1$, but since Painter couldn't remove a third vertex, $|M_{1,\ell-1}|=2$, which implies $\delta(\ell-1)\le-1$.
If $z$ is not marked, then $\delta(\ell-1)=-b(\ell-1)\le-1$.

Now suppose $y$ is marked and $x_2$ is not marked, which implies $b(\ell-1)\ge1$.
When $z\notin M_\ell$, then $e(\ell-1)=0$ and $\delta(\ell-1)\le-1$.
When $z$ is marked, $M_{1,\ell-1}=\set{x'}$
since Painter couldn't remove a third vertex, and thus $\delta(\ell-1)=1-b(\ell-1)=1-(q-1)\le-1$.

Case 2(b): When $q=2$ in Figure~\ref{fig:gscase2b}, the position is $G_{2^*,2^*,1}$,
which cannot occur on round $\ell-1$ by the minimality of $\ell$.
So we assume $q\ge3$.
Then $M_{1,\ell-1}=\set{x'}$ and $\delta(\ell-1)\le1-(q-1)\le-1$.

Case 2(c): Since Painter did not remove three vertices, $z$ is not marked, which implies $e(\ell-1)=0$.
Also $y$ is not marked, otherwise Painter would have removed $y$ instead of $y'$ following Rule 3.
Thus $b(\ell-1)\ge1$, implying $\delta(\ell-1)\le -1$.

Case 2(d): There is no connected marked set on round $\ell-1$ that produces $G^*_q$ on round $\ell$.
Thus this case does not occur.

Case 2(e): When $q=2$ in Figure~\ref{fig:gscase2e}, the position is $P_5$,
and the marked set must include both $y$ and $z$.
In this case Painter removing $y'$ and $z'$ violates Rule 2.
So we assume $q\ge3$.
The vertices $x_2,x_3,z',z,y,y'$ form a 6-cycle.
Removing $y'$ and $z'$ remove 4 edges,
and removing any two nonadjacent vertices on this 6-cycle will remove at least 4 edges.
Either $y,z \in M_{\ell-1}$ or $x_2,x_3\in M_{\ell-1}$.
So Painter removing $y'$ and $z'$ violates Rule 3 since either $\set{y,z'}$ or $\set{x_2,z'}$
would have removed at least as many edges while avoiding leaving $P_2$ as a component.

Case 2(f): To have a connected marked set,
both $y$ and $z$ must be marked,
and Painter would have removed $\set{z,y'}$ instead of $\set{y',z'}$.

Case 2(g): Both $y$ and $z$ must be marked,
and removing $\set{y,z'}$ removes more edges,
so Painter would not have removed $\set{y',z'}$.

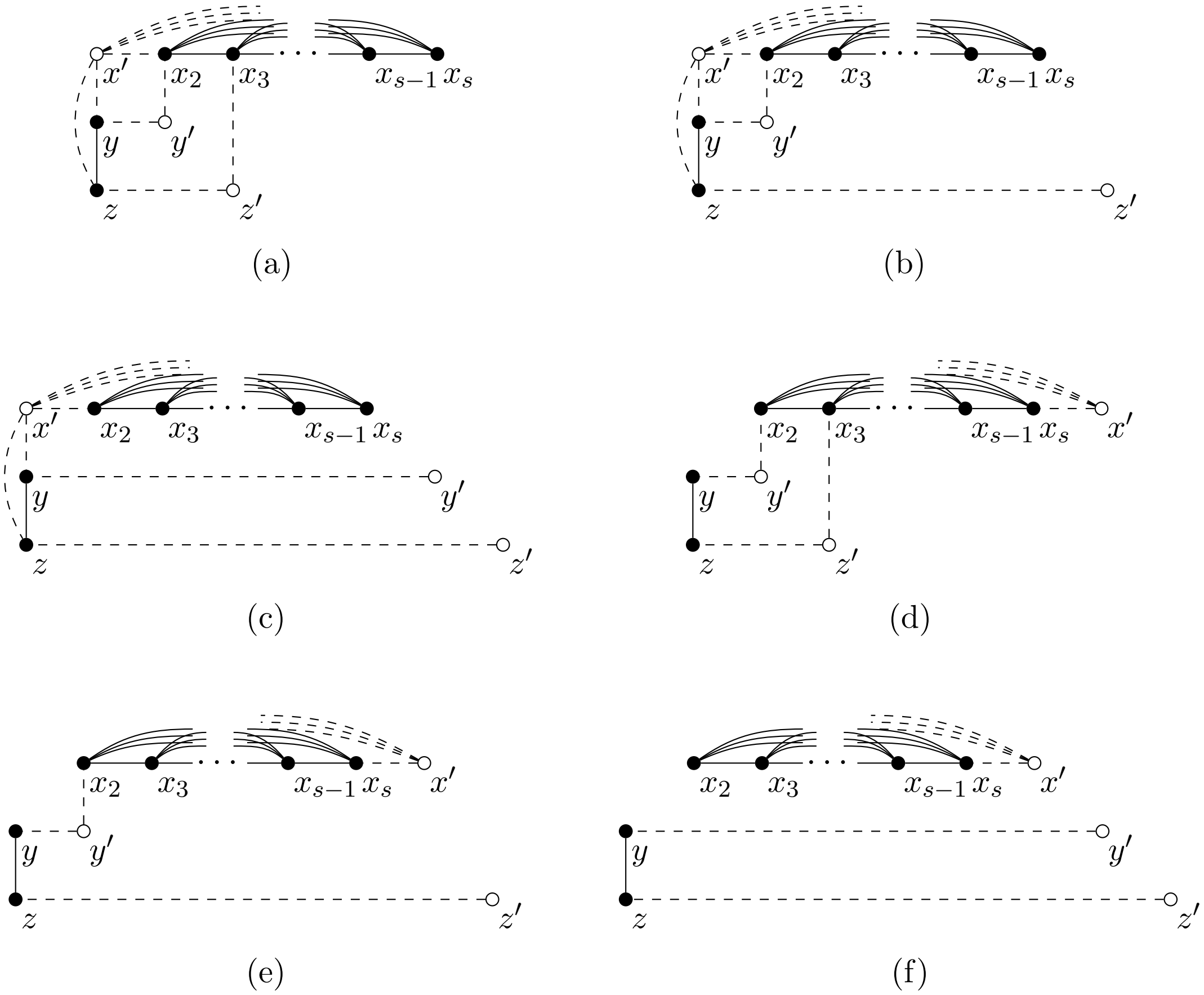
\begin{figure}
\centering
\begin{subfigure}{0.45\textwidth}
\centering
\begin{tikzpicture}[scale=.8]

% 1. Define Coordinates and Nodes in one step
\node[open, label={[vlabel]below right:$x'$}] (d1) at (0,0) {};
\node[vtx,  label={[vlabel]below right:$x_2$}] (t1) at (1,0) {};
\node[vtx,  label={[vlabel]below right:$x_3$}] (t2) at (2,0) {};
\node (c1) at (3,0) {$\cdots$};
\node[vtx,  label={[vlabel]below right:$x_{s-1}$}] (t3) at (4,0) {};
\node[vtx,  label={[vlabel]below right:$x_s$}] (t4) at (5,0) {};

\node[vtx,  label={[vlabel]below right:$y$}] (c2) at (0,-1) {};
\node[vtx,  label={[vlabel]below right:$z$}] (c3) at (0,-2) {};

\node[open, label={[vlabel]below right:$y'$}] (d2) at (1,-1) {};
\node[open, label={[vlabel]below right:$z'$}] (d3) at (2,-2) {};

% 2. Solid Edges (Drawn center-to-center to avoid gaps)
\draw (t1) -- (t2);
\draw (t3) -- (t4);
\draw (c2) -- (c3);

% Backbone extensions toward the dots
\coordinate (mid) at (2,0);
\draw (t2) -- ($(mid)+(0.6,0)$);
\draw (t3) -- ($(mid)+(1.4,0)$);

% 3. Multi-edges using loops for cleaner code
\foreach \h in {0,1,2} {
    \draw (t1) to [out=25+5*\h, in=180] ($(mid)+(0.6,.3+\h/10)$);
    \draw (t2) to [out=40+5*\h, in=180] ($(mid)+(0.8,.3 + \h/10 -.05)$);
    \draw (t4) to [out=155-5*\h, in=0] ($(mid)+(1.4,.3 + \h/10)$);
    \draw (t3) to [out=140-5*\h, in=0] ($(mid)+(1.2,.3 + \h/10 -0.05)$);
    \draw[dashed] (d1) to [out=20+5*\h, in=180] ($(mid)+(0.4,.5 + \h/10)$);
}

\draw[dashed] (d1) -- (t1);
\draw[dashed] (d1) -- (c2);
\draw[bend right, dashed] (d1) to (c3);
\draw[dashed] (d2) -- (t1);
\draw[dashed] (d2) -- (c2);
\draw[dashed] (d3) -- (t2);
\draw[dashed] (d3) -- (c3);

\end{tikzpicture}
\caption{}
\label{fig:gscase3a}
\end{subfigure}%
\begin{subfigure}{0.45\textwidth}
\centering
\begin{tikzpicture}[scale=.8]

\node[vtx,  label={[vlabel]below right:$x_2$}] (t1) at (1,0) {};
\node[vtx,  label={[vlabel]below right:$x_3$}] (t2) at (2,0) {};
\node (c1) at (3,0) {$\cdots$};
\node[vtx,  label={[vlabel]below right:$x_{s-1}$}] (t3) at (4,0) {};
\node[vtx,  label={[vlabel]below right:$x_s$}] (t4) at (5,0) {};

\node[vtx,  label={[vlabel]below right:$y$}] (c2) at (0,-1) {};
\node[vtx,  label={[vlabel]below right:$z$}] (c3) at (0,-2) {};

\node[open, label={[vlabel]below right:$x'$}] (d1) at (0,0) {};
\node[open, label={[vlabel]below right:$y'$}] (d2) at (1,-1) {};
\node[open, label={[vlabel]below right:$z'$}] (d3) at (6,-2) {};

\draw (t1) -- (t2);
\draw (t3) -- (t4);
\draw (c2) -- (c3);

\coordinate (mid) at (2,0);
\draw (t2) -- ($(mid)+(0.6,0)$);
\draw (t3) -- ($(mid)+(1.4,0)$);

\foreach \h in {0,1,2} {
    \draw (t1) to [out=25+5*\h, in=180] ($(mid)+(0.6,.3+\h/10)$);
    \draw (t2) to [out=40+5*\h, in=180] ($(mid)+(0.8,.3 + \h/10 -.05)$);
    \draw (t4) to [out=155-5*\h, in=0] ($(mid)+(1.4,.3 + \h/10)$);
    \draw (t3) to [out=140-5*\h, in=0] ($(mid)+(1.2,.3 + \h/10 -0.05)$);
    \draw[dashed] (d1) to [out=20+5*\h, in=180] ($(mid)+(0.4,.5 + \h/10)$);
}

\draw[dashed] (d1) -- (t1);
\draw[dashed] (d1) -- (c2);
\draw[bend right, dashed] (d1) to (c3);
\draw[dashed] (d2) -- (t1);
\draw[dashed] (d2) -- (c2);
\draw[dashed] (d3) -- (c3);

\end{tikzpicture}
\caption{}
\label{fig:gscase3b}
\end{subfigure}

\vspace{24pt}
\begin{subfigure}{0.45\textwidth}
\centering
\begin{tikzpicture}[scale=.8]

\node[vtx,  label={[vlabel]below right:$x_2$}] (t1) at (1,0) {};
\node[vtx,  label={[vlabel]below right:$x_3$}] (t2) at (2,0) {};
\node (c1) at (3,0) {$\cdots$};
\node[vtx,  label={[vlabel]below right:$x_{s-1}$}] (t3) at (4,0) {};
\node[vtx,  label={[vlabel]below right:$x_s$}] (t4) at (5,0) {};

\node[vtx,  label={[vlabel]below right:$y$}] (c2) at (0,-1) {};
\node[vtx,  label={[vlabel]below right:$z$}] (c3) at (0,-2) {};

\node[open, label={[vlabel]below right:$x'$}] (d1) at (0,0) {};
\node[open, label={[vlabel]below right:$y'$}] (d2) at (6,-1) {};
\node[open, label={[vlabel]below right:$z'$}] (d3) at (7,-2) {};

\draw (t1) -- (t2);
\draw (t3) -- (t4);
\draw (c2) -- (c3);

\coordinate (mid) at (2,0);
\draw (t2) -- ($(mid)+(0.6,0)$);
\draw (t3) -- ($(mid)+(1.4,0)$);

\foreach \h in {0,1,2} {
    \draw (t1) to [out=25+5*\h, in=180] ($(mid)+(0.6,.3+\h/10)$);
    \draw (t2) to [out=40+5*\h, in=180] ($(mid)+(0.8,.3 + \h/10 -.05)$);
    \draw (t4) to [out=155-5*\h, in=0] ($(mid)+(1.4,.3 + \h/10)$);
    \draw (t3) to [out=140-5*\h, in=0] ($(mid)+(1.2,.3 + \h/10 -0.05)$);
    \draw[dashed] (d1) to [out=20+5*\h, in=180] ($(mid)+(0.4,.5 + \h/10)$);
}

\draw[dashed] (d1) -- (t1);
\draw[dashed] (d1) -- (c2);
\draw[bend right, dashed] (d1) to (c3);
\draw[dashed] (d2) -- (c2);
\draw[dashed] (d3) -- (c3);

\end{tikzpicture}
\caption{}
\label{fig:gscase3c}
\end{subfigure}
\begin{subfigure}{0.45\textwidth}
\centering
\begin{tikzpicture}[scale=.8]

\node[vtx,  label={[vlabel]below right:$x_2$}] (t1) at (1,0) {};
\node[vtx,  label={[vlabel]below right:$x_3$}] (t2) at (2,0) {};
\node (c1) at (3,0) {$\cdots$};
\node[vtx,  label={[vlabel]below right:$x_{s-1}$}] (t3) at (4,0) {};
\node[vtx,  label={[vlabel]below right:$x_s$}] (t4) at (5,0) {};

\node[vtx,  label={[vlabel]below right:$y$}] (c2) at (0,-1) {};
\node[vtx,  label={[vlabel]below right:$z$}] (c3) at (0,-2) {};

\node[open, label={[vlabel]below right:$y'$}] (d1) at (1,-1) {};
\node[open, label={[vlabel]below right:$x'$}] (d2) at (6,0) {};
\node[open, label={[vlabel]below right:$z'$}] (d3) at (2,-2) {};

\draw (t1) -- (t2);
\draw (t3) -- (t4);
\draw (c2) -- (c3);

\coordinate (mid) at (2,0);
\draw (t2) -- ($(mid)+(0.6,0)$);
\draw (t3) -- ($(mid)+(1.4,0)$);

\foreach \h in {0,1,2} {
    \draw (t1) to [out=25+5*\h, in=180] ($(mid)+(0.6,.3+\h/10)$);
    \draw (t2) to [out=40+5*\h, in=180] ($(mid)+(0.8,.3 + \h/10 -.05)$);
    \draw (t4) to [out=155-5*\h, in=0] ($(mid)+(1.4,.3 + \h/10)$);
    \draw (t3) to [out=140-5*\h, in=0] ($(mid)+(1.2,.3 + \h/10 -0.05)$);
    \draw[dashed] (d2) to [out=160-5*\h, in=0] ($(mid)+(1.6,.5 + \h/10)$);
}

\draw[dashed] (d2) -- (t4);
\draw[dashed] (d1) -- (t1);
\draw[dashed] (d1) -- (c2);
\draw[dashed] (d3) -- (c3);
\draw[dashed] (d3) -- (t2);

\end{tikzpicture}
\caption{}
\label{fig:gscase3d}
\end{subfigure}

\vspace{24pt}
\begin{subfigure}{0.45\textwidth}
\centering
\begin{tikzpicture}[scale=.8]

\node[vtx,  label={[vlabel]below right:$x_2$}] (t1) at (1,0) {};
\node[vtx,  label={[vlabel]below right:$x_3$}] (t2) at (2,0) {};
\node (c1) at (3,0) {$\cdots$};
\node[vtx,  label={[vlabel]below right:$x_{s-1}$}] (t3) at (4,0) {};
\node[vtx,  label={[vlabel]below right:$x_s$}] (t4) at (5,0) {};

\node[vtx,  label={[vlabel]below right:$y$}] (c2) at (0,-1) {};
\node[vtx,  label={[vlabel]below right:$z$}] (c3) at (0,-2) {};

\node[open, label={[vlabel]below right:$y'$}] (d1) at (1,-1) {};
\node[open, label={[vlabel]below right:$x'$}] (d2) at (6,0) {};
\node[open, label={[vlabel]below right:$z'$}] (d3) at (7,-2) {};

\draw (t1) -- (t2);
\draw (t3) -- (t4);
\draw (c2) -- (c3);

\coordinate (mid) at (2,0);
\draw (t2) -- ($(mid)+(0.6,0)$);
\draw (t3) -- ($(mid)+(1.4,0)$);

\foreach \h in {0,1,2} {
    \draw (t1) to [out=25+5*\h, in=180] ($(mid)+(0.6,.3+\h/10)$);
    \draw (t2) to [out=40+5*\h, in=180] ($(mid)+(0.8,.3 + \h/10 -.05)$);
    \draw (t4) to [out=155-5*\h, in=0] ($(mid)+(1.4,.3 + \h/10)$);
    \draw (t3) to [out=140-5*\h, in=0] ($(mid)+(1.2,.3 + \h/10 -0.05)$);
    \draw[dashed] (d2) to [out=160-5*\h, in=0] ($(mid)+(1.6,.5 + \h/10)$);
}

\draw[dashed] (d2) -- (t4);
\draw[dashed] (d1) -- (t1);
\draw[dashed] (d1) -- (c2);
\draw[dashed] (d3) -- (c3);

\end{tikzpicture}
\caption{}
\label{fig:gscase3e}
\end{subfigure}
\begin{subfigure}{0.45\textwidth}
\centering
\begin{tikzpicture}[scale=.8]

\node[vtx,  label={[vlabel]below right:$x_2$}] (t1) at (1,0) {};
\node[vtx,  label={[vlabel]below right:$x_3$}] (t2) at (2,0) {};
\node (c1) at (3,0) {$\cdots$};
\node[vtx,  label={[vlabel]below right:$x_{s-1}$}] (t3) at (4,0) {};
\node[vtx,  label={[vlabel]below right:$x_s$}] (t4) at (5,0) {};

\node[vtx,  label={[vlabel]below right:$y$}] (c2) at (0,-1) {};
\node[vtx,  label={[vlabel]below right:$z$}] (c3) at (0,-2) {};

\node[open, label={[vlabel]below right:$y'$}] (d1) at (7,-1) {};
\node[open, label={[vlabel]below right:$x'$}] (d2) at (6,0) {};
\node[open, label={[vlabel]below right:$z'$}] (d3) at (8,-2) {};

\draw (t1) -- (t2);
\draw (t3) -- (t4);
\draw (c2) -- (c3);

\coordinate (mid) at (2,0);
\draw (t2) -- ($(mid)+(0.6,0)$);
\draw (t3) -- ($(mid)+(1.4,0)$);

\foreach \h in {0,1,2} {
    \draw (t1) to [out=25+5*\h, in=180] ($(mid)+(0.6,.3+\h/10)$);
    \draw (t2) to [out=40+5*\h, in=180] ($(mid)+(0.8,.3 + \h/10 -.05)$);
    \draw (t4) to [out=155-5*\h, in=0] ($(mid)+(1.4,.3 + \h/10)$);
    \draw (t3) to [out=140-5*\h, in=0] ($(mid)+(1.2,.3 + \h/10 -0.05)$);
    \draw[dashed] (d2) to [out=160-5*\h, in=0] ($(mid)+(1.6,.5 + \h/10)$);
}

\draw[dashed] (d2) -- (t4);
\draw[dashed] (d1) -- (c2);
\draw[dashed] (d3) -- (c3);

\end{tikzpicture}
\caption{}
\label{fig:gscase3f}
\end{subfigure}

\caption{Lemma~\ref{lem:Gs} Case 3 Positions}
\label{fig:gscase3}
\end{figure}

Case 3: $|D_{\ell-1}|=3$.
The position on round $\ell-1$ is one listed in Figure~\ref{fig:gscase3}.
Note that $e(\ell-1)=0$ since a vertex is removed from every row.
Thus $\delta(\ell-1)\le-1$ unless Lister marks all vertices.
In each position, we will show that if Lister marks all vertices,
then Painter would have removed a different marked set.
Specifically, Painter would have removed $\set{x_2, y, z'}$ instead of $\set{x',y',z'}$ in each case.

Note that since one vertex is removed from each row,
the number of horizontal edges removed by either marked set is $q-1 + 1 + 1 = q+1$.
Thus when comparing the edges removed by $\set{x',y',z'}$ and $\set{x_2,y,z'}$,
it suffices to compare the number of vertical edges removed by each set.
The table in Figure~\ref{fig:gscase3_2} shows which rule is broken for each position from Figure~\ref{fig:gscase3}.

\begin{figure}
\centering
\begin{tabular}{c|c|c|c}
\hline
Case & \makecell{Vertical edges \\removed by $\set{x',y',z'}$} & \makecell{Vertical edges \\removed by $\set{x_2,y,z'}$} & Rule broken\\
\hline
3(a) & 4 & 4 & Rule 3\\
3(b) & 3 & 3 & Rule 3\\
3(c) & 2 & 2 & Rule 3\\
3(d) & 2 & 3 & Rule 2\\
3(e) & 1 & 2 & Rule 2\\
3(f) & 0 & 1 & \makecell{Rule 2 and \\Disconnected marked set}\\
\hline
\end{tabular}
\caption{Rules broken if Painter removed $\set{x',y',z'}$ instead of $\set{x_2,y,z'}$}
\label{fig:gscase3_2}
\end{figure}
\end{proof}

We now have all of the necessary lemmas to complete the proof of Theorem~\ref{thm:main}.

\begin{proof}[Proof of Theorem~\ref{thm:main}]
As outlined in Section~\ref{sec:setup}, it suffices to show that $\Delta(k)=\sum_{j=1}^k\delta(j)\le0$ for all $k\ge1$.
Lemma~\ref{lem:dcases} describes all positions where $\delta(\ell)>0$ for some round $\ell$.
If none of these positions are reached during the game, then $\delta(k)\le0$ for all $k$ and thus $\Delta(k)\le0$ for all $k$ as well.
Otherwise, there is some earliest round $\ell$ in which one of these positions is reached,
and Lemmas~\ref{lem:type1}--\ref{lem:Gs} prove that for any such position $\Delta(\ell-1)\le -m(G)$,
where $m(G)$ is the maximum of $\sum_{j\ge \ell} \delta(j)$ that Lister can achieve when starting the game from $G$.
For $k\ge \ell$, we then have $\Delta(k) \le \Delta(\ell-1)+\sum_{j=\ell}^k \le -m(G) + m(G) = 0$, completing the proof.
\end{proof}

Theorem~\ref{thm:main} and Corollary~\ref{cor:rook} are only for graphs based on Ferrers diagrams with at most 3 rows.
We conjecture that a similar pattern holds for rook graphs with any number of rows.

\begin{conj}\label{conj:rook1}
For all $n\ge m$, $\s(K_m\cart K_n)=\Sigma(K_m\cart K_n)=m{n+1\choose 2}$
\end{conj}

Note that $\Sigma(K_m\cart K_n)=m{n+1\choose 2}$ since no color may appear more than $m$ times,
so the lowest sum of a proper coloring is $m(1+2+\cdots+n)$.
If Conjecture~\ref{conj:rook1} is true, then it implies the following stronger result about cartesian products where just one of the graphs is a clique.

\begin{conj}\label{conj:product}
Suppose $H$ is an $m$-vertex graph and $n\ge m$,
then $\s(H\cart K_n)=\Sigma(H\cart K_n)=m\binom{n+1}{2}$
\end{conj}

For cases when rows do not necessarily all have the same number of vertices,
we conclude with a conjecture about arbitrary Ferrers rook graphs.

\begin{conj}\label{conj:ferrers}
If $G$ is a Ferrers rook graph, then $\s(G)=\Sigma(G)$.
\end{conj}

\begin{appendices}
\section{Python and SageMath Code}\label{sec:code}

The code shared below verifies the computations we referenced in the paper.
The complete set of files is available on GitHub~\citep{MahoneyGithub},
which include some additional optimizations and more detailed output.
Each game position $G$ is encoded a list of vertices in \verb+(row, col)+ format.
For example $G_{2,2,1}$ is encoded as \verb+[(0,0), (0,1), (1,0), (1,1), (2,0)]+ and
$G_{2^*,2^*,2^*}$ is encoded as \verb+[(0,0), (0,1), (1,0), (1,2), (2,0), (2,3)]+.

The following Python code computes the $m(G)$ values for all induced subgraphs of $G_{5,5,5}$,
which includes all graphs $G_{r,s,t}$ with $r\le 5$ and agrees with the values in Figure~\ref{fig:m}.
The function \verb+delta(G,M,D)+ computes $\delta(k)=e(k)-b(k)$ given the marked set $M$ and removed set $D$.
The function \verb+m(G)+ implements a depth-first search with memoization to compute
the maximum of $\sum_{i\ge1}(e(i)-b(i))$ when starting the game from the graph $G$.
Painter's response follows the three rules in Remark~\ref{rem:painter}.

\begin{lstlisting}
"""
DESCRIPTION:
    delta(G,M,D):
        Computes delta(k) = e(k) - b(k) when M is the set of marked vertices and D is the set of deleted vertices on round k
    m(G):
        Computes the maximum of sum(e(i)-b(i)) starting from G with the following assumptions:
            Assumes G is a subgraph of G_{r,s,t}, encoded as a list of vertices in (row,col) format
                E.g. G_{2,2,1} is achieved with [(0,0), (0,1), (1,0), (1,1), (2,0)]
                and G_{2*,2*,2*} is achieved with [(0,0), (0,1), (1,0), (1,2), (2,0), (2,3)]
            Does not assume Lister marks a connected set of vertices
            Assumes Painter responds according to the three rules above
        Uses memoization to store values for subgraphs

DEPENDENCIES: Python 3

AUTHOR: Tom Mahoney
DATE: 6/11/2026
LICENSE: MIT License
"""
from itertools import chain, combinations

def powerset(S):
    return chain.from_iterable(combinations(S, r) for r in range(len(S)+1))

def is_independent(M,D):
    cols = [c for (r,c) in D]
    rows = [r for (r,c) in D]
    # If D has multiple vertices from any row or column, then set(rows) or
    # set(cols) will have fewer elements than rows or cols.
    return len(set(rows)) == len(rows) and len(set(cols)) == len(cols)

def delta(G,M,D):
    del_rows = set([r for (r,c) in D])
    cols = set([c for (r,c) in G])
    e = 0
    for (r,c) in M:
        if r not in del_rows:
            e += 1
    b = 0
    for i in del_rows:
        for j in cols:
            if (i,j) in G and (i,j) not in M:
                b += 1
    return e-b

def m(G, memo={}):
    if len(G) <= 1:
        return 0
    t = tuple(sorted(G))
    if t in memo:
        return memo[t]
    max_score = 0
    for M in powerset(G):
        if len(M) == 0:
            continue
        min_score = 10**10
        for D in powerset(M):
            # Always 1 <= |D| <= 3
            if 1 <= len(D) <= 3 and is_independent(M,D):
                G2 = G.copy()
                G2 = list(set(G2)-set(D))
                val = delta(G2,M,D) + m(G2, memo=memo)
                min_score = min(min_score,val)
        max_score = max(min_score,max_score)
    memo[t] = max_score
    return max_score

# Finds all induced subgraphs of G_{5,5,5} for which m(G)>0
memo = {}
found = dict()
positions = ((r,s,t) for r in range(1,5) for s in range(1,r+1) for t in range(s+1))
for (r,s,t) in positions:
    row0 = [(0,i) for i in range(r)]
    for row1_i in combinations(range(1,5),s-1): # assume (1,0) is one of the "s" vertices in row1
        row1 = [(1,0)] + [(1,i) for i in row1_i]
        for row2_j in combinations(range(5),t):
            row2 = [(2,j) for j in row2_j]
            G = row0 + row1 + row2
            val = m(G, memo)
            if val > 0:
                print(f"G = {key}\nm(G) = {val}")
\end{lstlisting}

The following is SageMath code that computes the sum-color cost and chromatic sum of $G_{r,s,t}$ for $t\le s \le r \le 5$.
It also verifies that Painters strategy in Remark~\ref{rem:painter} is optimal for these graphs;
no matter what move Painter makes, as long as it follows Rules 1--3, Lister cannot score more than $\s(G_{r,s,t})$ points.
The functions \verb+sum_color_cost(G,memo)+ and \verb+scc_paint_strat(G,memo)+ are both depth-first searches with memoization to compute
the sum-color cost of $G_{r,s,t}$ and the optimal score for Lister against the strategy in Remark~\ref{rem:painter}, respectively.
The function \verb+chromatic_sum(G)+ is a brute-force search over all proper colorings to find the one with minimum sum.
In general, a coloring achieving the chromatic sum may require using more colors than the chromatic number,
but for rook graphs with at most three rows that are not themselves a complete graph,
the number of colors required is never more than the maximum degree, which is at most $r+1$~\citep{MM}.
In practice, we have not found a case where the optimal coloring realizing the chromatic sum requires more colors than the chromatic number.

\begin{lstlisting}
from sage.graphs.independent_sets import IndependentSets
from sage.graphs.graph_coloring import all_graph_colorings
from itertools import combinations, chain

def G_rst(r,s,t):
    G = Graph()
    vxs = [(0,i) for i in range(r)] + [(1,i) for i in range(s)] + [(2,i) for i in range(t)]
    for (r0,c0), (r1,c1) in combinations(vxs,2):
        if r0 == r1 or c0 == c1:
            G.add_edge((r0,c0),(r1,c1))
    return G

def coloring_sum(coloring):
    total = 0
    for color in coloring:
        total += (color+1) * len(coloring[color])
    return total

def chromatic_sum(r,s,t):
    G = G_rst(r,s,t)
    best = math.inf
    max_clique = G.clique_number()
    colorings = chain(
        all_graph_colorings(G, max_clique),
        all_graph_colorings(G, max_clique + 1),
        all_graph_colorings(G, max_clique + 2)
    )
    for c in colorings:
        best = min(best, coloring_sum(c))
    return best

def sum_color_cost(G, memo={}):
    # Base case: if G has no edges, sum_color_cost(G) is the number of vertices
    if G.size() == 0:
        return G.order()
    # The "canonical_label" of G reduces isomorphic graphs
    # to the same dictionary key for memoization
    key = Graph(G.canonical_label(),immutable=True)
    if key in memo:
        return memo[key]
    max_score = 0
    # Lister chooses a set M of vertices that induces a connected subgraph H
    for H in G.connected_subgraph_iterator():
        M = H.vertices()
        min_score = 10**10
        # Painter chooses a maximal independent subset D of M
        for D in IndependentSets(H, maximal = True):
            G2 = G.copy()
            G2.delete_vertices(D)
            # The score for this move is |M| + sum_color_cost(G2)
            val = len(M) + sum_color_cost(G2, memo)
            # Painter wants a move that minimizes the score
            min_score = min(min_score, val)
        # Lister wants a move that maximizes the score
        max_score = max(min_score, max_score)
    memo[key] = max_score
    return memo[key]

# D is an independent set, so sum_{v\in D} d(v) counts edges lost by removing D
def edge_count(G, D):
    return sum(G.degree(v) for v in D)

# Rule 3: check if G - D contains a component that is P_2 or P_4.
def has_even_path_component(G, D):
    G2 = G.copy()
    G2.delete_vertices(D)
    for H in G2.connected_components_subgraphs():
        if H.is_path():
            if H.order() in [2,4]:
                return True
    return False

def scc_paint_strat(G, memo={}):
    if G.size() == 0:
        return G.order()
    key = G.canonical_label().graph6_string()
    if key in memo:
        return memo[key]
    max_score = 0
    for H in G.connected_subgraph_iterator():
        M = H.vertices()
        # Rule 1: Only consider maximum independent subsets
        max_indep_sets = [D for D in IndependentSets(H, maximal = True) if len(D) == len(H.independent_set())]
        # Rule 2: Maximize the number of deleted edges
        max_edges = max(edge_count(G,D) for D in max_indep_sets)
        moves = [D for D in max_indep_sets if edge_count(G,D) == max_edges]
        # Rule 3: When possible, avoid creating an even path as a component
        if any(not has_even_path_component(G,D) for D in moves):
            moves = [D for D in moves if not has_even_path_component(G,D)]
        for D in moves:
            G2 = G.copy()
            G2.delete_vertices(D)
            val = len(M) + scc_paint_strat(G2, memo)
            # Painter seeks to minimize the score, but in this case, we want to
            # prove the stronger statement that ANY move satisfying Rules 1--3
            # is optimal. So, subject to these rules, Painter keeps the "worst" (maximum) move
            max_score = max(max_score, val)
    memo[key] = max_score
    return max_score

# Compare the results of the sum-color cost of G_{r,s,t} for all t <= s <= r <= 5 to
# (1) the chromatic sum of G_{r,s,t} and
# (2) when Painter follows the strategy given by Rules 1--3
positions = ((r, s, t) for r in range(1, 6) for s in range(1, r+1) for t in range(1, s+1))
scc_memo = dict()
strat_memo = dict()
for (r, s, t) in positions:
    print(r,s,t)
    G = G_rst(r, s, t)
    # The chromatic sum is expensive to compute, but (r+1 choose 2) + (s+1 choose 2) + (t+1 choose 2)
    # is a lower bound on the chromatic sum. If the sum-color cost equals this lower bound,
    # then so too must the chromatic sum. Thus we only compute the chromatic sum when the sum-color cost
    # exceeds this lower bound
    if sum_color_cost(G, memo=scc_memo) > r*(r+1)//2 + s*(s+1)//2 + t*(t+1)//2:
        if sum_color_cost(G, memo=scc_memo) > chromatic_sum(r,s,t):
            print("sum_color_cost(G) > chromatic_sum(G)", (r,s,t))
    if scc_paint_strat(G, memo=strat_memo) > sum_color_cost(G, memo=scc_memo):
        print("Painter's 3 Rules performs worse on", (r,s,t))
    # No such triples exist, so nothing is printed in either case
\end{lstlisting}

\end{appendices}

\end{document}